\RequirePackage{fix-cm}
\documentclass[smallextended]{svjour3}       
\smartqed  
\usepackage{graphicx}
\usepackage{amsmath,amssymb,mathtools,graphicx}
\usepackage[T1]{fontenc}
\usepackage{lmodern}
\usepackage{bm}
\usepackage{microtype}
\usepackage{xurl}
\usepackage[hidelinks]{hyperref}
\journalname{Mathematical Programming}
\renewcommand{\subclassname}{\textbf{Mathematics Subject Classification (2020)}\enspace}
\renewcommand{\makeheadbox}{}
\renewcommand{\subclassname}{\textbf{Mathematics Subject Classification (2020)}\enspace}
\providecommand{\doi}[1]{}
\renewcommand{\doi}[1]{\url{https://doi.org/#1}}
\hypersetup{pdftitle={A Same-Radius Guarantee for Projected Gradient Descent in Convex Optimization},pdfauthor={Yinlu Wei, Zhihan Zhu, Yong Xia}}

\newcommand{\matrixB}{\bm{B}}
\newcommand{\matrixI}{\bm{I}}

\newcommand{\vecb}{\bm{b}}
\newcommand{\vecd}{\bm{d}}
\newcommand{\vecdelta}{\bm{\delta}}
\newcommand{\vece}{\bm{e}}
\newcommand{\vecg}{\bm{g}}
\newcommand{\vecn}{\bm{n}}
\newcommand{\vecp}{\bm{p}}
\newcommand{\vecphi}{\bm{\phi}}

\newcommand{\vecs}{\bm{s}}
\newcommand{\vect}{\bm{t}}
\newcommand{\vecu}{\bm{u}}
\newcommand{\vecv}{\bm{v}}
\newcommand{\vecw}{\bm{w}}
\newcommand{\vecx}{\bm{x}}
\newcommand{\vecy}{\bm{y}}
\newcommand{\vecz}{\bm{z}}
\newcommand{\R}{\mathbb R}
\newcommand{\ip}[2]{\langle #1,#2\rangle}
\newcommand{\norm}[1]{\lVert #1\rVert}
\newcommand{\ball}{\overline B}

\DeclareMathOperator*{\argmin}{arg\,min}
\numberwithin{equation}{section}

\begin{document}
\title{A Same-Radius Guarantee for Projected Gradient Descent in Convex Optimization}
\titlerunning{A Same-Radius Guarantee for PGD in Convex Optimization}

\author{Yinlu Wei$^{1}$\and Zhihan Zhu$^{1}$\and Yong Xia$^{1,2}$}
\authorrunning{Y. Wei, Z. Zhu and Y. Xia}

\institute{
$^{1}$School of Mathematical Sciences, Beihang University, Beijing, China\\
\email{\{yinlu\_we, zhihanzhu, yxia\}@buaa.edu.cn}
\at
$^{2}$Corresponding author: Yong Xia
}








\date{}

\maketitle

\begin{abstract}
We identify a same-radius property of projected gradient descent:
for a convex $L$-smooth objective over a closed convex set, every iterate with stepsize $1/L$ achieves at least $83.9\%$ of the best objective decrease attainable by any feasible point no farther from the starting point than the iterate itself. 
The sharp factor $\rho_\star=0.839286755214\ldots$ is attained
after one step on a two-dimensional convex quadratic.
In contrast, even on a fixed disk with a fixed strongly convex quadratic, the supremum of the same-radius ratio over all nonzero steps along the first Frank--Wolfe search segment can be arbitrarily small. 
For an unconstrained accelerated gradient scheme, we obtain guarantees of $1/2$ at the auxiliary iterate's radius and $3/5$ at the main iterate's own radius.

\keywords{Projected gradient descent \and Objective decrease \and Smooth convex optimization \and Worst-case analysis \and Trust-region methods}
\subclass{90C25 \and 90C30 \and 65K05}
\end{abstract}

\section{Introduction}\label{sec:ver5-intro}

Consider the convex optimization problem
\[
    \min_{x\in P} f(x),
\]
where $P\subseteq\mathbb{R}^n$ is nonempty, closed, and convex, and
$f\colon\mathbb{R}^n\to\mathbb{R}$ is convex and globally $L$-smooth
for some $L>0$. Starting from $x_0\in P$, the classical projected gradient descent
(PGD) with fixed stepsize $1/L$ generates
\[
    x_{k+1}=\Pi_P\bigl(x_k-L^{-1}\nabla f(x_k)\bigr),
    \qquad k\geq 0,
\]
where $\Pi_P$ denotes Euclidean projection onto $P$
\cite{Bauschke2017,Bertsekas1976}. If a minimizer $x^\star\in P$ exists, the classical convergence
bound for PGD is
\[
    f(x_k)-f(x^\star)
    \leq \frac{L\|x_0-x^\star\|^2}{2k},
    \qquad k\geq 1.
\]
This bound measures how far the current iterate is from solving
the original problem. When PGD is used as an inner solver, however,
the outer algorithm may request a trial point after only a few steps.
At that point, it is also natural to ask what those steps have
already accomplished.

\begin{quote}
    \emph{What has projected gradient descent already optimized
    before it converges?}
\end{quote}

To make this question precise, we compare $x_k$ with every feasible
point that lies no farther from $x_0$ than $x_k$ does. With
$r_k=\|x_k-x_0\|$, the benchmark is the largest objective decrease
available within that displacement budget:
\begin{equation}\label{eq:ver5-reference}
 D^\star(r_k)=f(x_0)-
 \min\bigl\{f(u):u\in P,\ \|u-x_0\|\leq r_k\bigr\}.
\end{equation}

We prove that every PGD iterate $x_k$ with $k\geq 1$ attains at least
$83.9\%$ of this decrease. More precisely, writing $D_k=f(x_0)-f(x_k)$,
we have
\begin{equation}\label{eq:ver5-main}
 D_k\geq \rho_\star D^\star(r_k),\qquad
 \rho_\star=0.839286755214\ldots,\qquad k\geq 1.
\end{equation}
The constant is sharp. A single step on an unconstrained
two-dimensional convex quadratic attains equality with positive
reference decrease. For $k\geq2$, a strictly larger factor holds uniformly.

The proof also gives a bound on the best feasible decrease at
any radius $R$, with a correction proportional to $R^2-r_k^2$.
This bound remains valid when only the final stepsize is shortened
before projection. 

Related comparisons arise in the study of early stopping.
Tibshirani~\cite{Tibshirani2015Stagewise} discusses using the norm
of a stagewise iterate as a constraint radius and gives an additive
error bound at a radius that can exceed that norm.
For problems with unattained infimum, Ji et al.~\cite{Ji2020}
relate the limiting direction of gradient descent to that of a
regularization path. Wu et al.~\cite{Wu2025} bound the distance
between gradient iterates and quadratically regularized minimizers.
Here the actual displacement fixes the comparison radius, and
the guarantee measures the fraction of the best objective decrease
attained at each finite iteration.

As an application, we consider trust-region subproblems
\cite{Conn2000}, for which the radius is prescribed before the
iteration begins. The stronger comparison gives a certified
boundary return, and a residual test also allows a certified
interior return. For a convex quadratic over a Euclidean ball,
the boundary Cauchy point achieves the sharp factor $\rho_\star$ whenever the first gradient trial with stepsize $1/L$ reaches or crosses the sphere.

The same-radius comparison also distinguishes projected gradient descent from Frank--Wolfe. Even on a fixed disk with a fixed strongly convex quadratic objective, the first Frank--Wolfe direction can impose an arbitrarily small upper bound on the same-radius ratio, regardless of how the stepsize is chosen.
For an unconstrained accelerated gradient scheme, the guarantee
depends on the choice of comparison radius. We obtain a factor
of $3/5$ at the main iterate's own radius and an asymptotically
sharp factor of $1/2$ at the auxiliary radius.

The remainder of this paper is organized as follows.
Section~2 states the main results and establishes sharpness.
Section~3 proves the comparison inequality, with the scalar
estimates deferred to Appendix~A. Section~4 applies the comparison
to trust-region subproblems with a prescribed radius.
Section~5 examines the same-radius guarantees of accelerated
gradient and Frank--Wolfe. Section~6 concludes.

\section{The same-radius bound and its sharpness}\label{sec:main}

Among all feasible points within distance $r_1$ of $\vecx_0$,
the first PGD iterate $\vecx_1$ minimizes the linearization of
$f$ at $\vecx_0$. Indeed, for every $\vecu\in P$ with
$\norm{\vecu-\vecx_0}\le r_1$,
projection optimality gives
\[
 \ip{\nabla f(\vecx_0)}{\vecu-\vecx_1}
 \ge \frac L2\bigl(r_1^2-\norm{\vecu-\vecx_0}^2
                         +\norm{\vecu-\vecx_1}^2\bigr)\ge0 .
\]
This linear subproblem also arises in broximal gradient
descent~\cite[Eq.~(5)]{RichtarikGruntkowskaLi2026}.

For the quadratic in Section~\ref{sec:sharp}, one can decrease
$f$ further by moving along the sphere through $\vecx_1$.
Even a sharp one-step bound for the actual decrease cannot
simply be iterated. Applying it at $\vecx_i$ would center the
comparison ball at $\vecx_i$, whereas \eqref{eq:ver5-reference}
keeps the center fixed at $\vecx_0$. We therefore compare the
iterates with a single feasible point $\vecu$ throughout the
run, measuring all displacements from $\vecx_0$.

\subsection{The sharp factor and a certificate for every radius}

To express both the sharp factor in \eqref{eq:ver5-main} and
the bound at other radii, let $c\in(0,1)$ be the unique root
of $c^3+c^2+c=1$ and set
\begin{equation}\label{eq:constants}
 \rho=\rho_\star=c+c^2=c^{-1}-1,\qquad \lambda=\frac{1-c}{2}.
\end{equation}
Equivalently, $\rho_\star$ is the unique positive root of
$\rho_\star^3+2\rho_\star^2=2$.

\begin{theorem}[Sharp decrease bound for fixed-step PGD]\label{thm:main}
Let $P\subseteq\R^n$ be nonempty, closed and convex, and let $f:\R^n\to\R$ be convex and differentiable. Choose $L>0$ such that $\nabla f$ is globally $L$-Lipschitz. From any $\vecx_0\in P$, run projected gradient descent with the fixed stepsize $1/L$. Then at every index $k\ge1$,
\begin{equation}\label{eq:ratio}
 D_k\ge \rho_\star D^\star(r_k),\qquad \rho_\star=0.839286755214\ldots .
\end{equation}
This is the largest constant valid for all such problems and all $k\ge1$. Equality with positive reference decrease occurs at $k=1$ for a convex quadratic on $\R^2$.
\end{theorem}

Theorem~\ref{thm:main} also covers the case $D^\star(r_k)=0$. Let $L_f$ be the least Lipschitz constant of $\nabla f$. For any fixed stepsize $\alpha>0$ with $\alpha L_f\le1$, we may take $L=1/\alpha$ in the theorem.

In Theorem~\ref{thm:main} the iterate determines the radius, but a prescribed radius may fall between two successive displacements. The next comparison allows us to shorten the final step without changing the earlier iterates.



Write $\ball(\vecv,R)$ for the closed Euclidean ball of radius
$R$ centered at $\vecv$. We extend \eqref{eq:ver5-reference}
to arbitrary $R\ge0$ by setting
\[
 D^\star(R)=f(\vecx_0)-
       \min_{\vecu\in P\cap\ball(\vecx_0,R)} f(\vecu).
\]
The minimum exists by compactness, even if $f$ has no minimizer
on $P$. For a feasible point $\vecy$ at distance
$r=\norm{\vecy-\vecx_0}$ with $D^\star(r)>0$, we denote its
same-radius ratio by
$\mathcal R_{\vecx_0}(\vecy)=[f(\vecx_0)-f(\vecy)]/D^\star(r)$.

\begin{proposition}[Signed comparison and value certificate]\label{thm:strong}
Under the assumptions of Theorem~\ref{thm:main}, take $\vecx_0=0$. Given $N\ge1$ and $0<\tau\le1$, generate
\begin{equation}\label{eq:iteration}
 \vecx_{i+1}=\Pi_P\!\left(\vecx_i-\frac{\eta_i}{L}\nabla f(\vecx_i)\right),\qquad
 \eta_i=\begin{cases}1,&0\le i<N-1,\\ \tau,&i=N-1.\end{cases}
\end{equation}
Set $\vecd=\vecx_N$, $T=N-1+\tau$, $H=T/L$, $r=\norm\vecd$ and $D=f(0)-f(\vecd)$. For every $\vecu\in P$,
\begin{equation}\label{eq:strong}
 D-\rho[f(0)-f(\vecu)]\ge\frac{\lambda}{H}\bigl(r^2-\norm\vecu^2\bigr).
\end{equation}
Equivalently, the same iterate certifies that
\begin{equation}\label{eq:affine}
 D^\star(R)\le\frac{D}{\rho_\star}+\frac{c}{2H}(R^2-r^2),\qquad R\ge0 .
\end{equation}
\end{proposition}

The right-hand side of \eqref{eq:affine} is affine in $R^2$, and $H$ is the sum of the stepsizes. For $k$ full steps, $H=k/L$. Since $2\lambda=\rho_\star c$, solving \eqref{eq:strong} for $f(0)-f(\vecu)$ and maximizing over $P\cap\ball(0,R)$ gives \eqref{eq:affine}. Conversely, take $R=\norm{\vecu}$ in \eqref{eq:affine}. For any prescribed $R\ge r$, the observed point gives the upper end of the interval
\[
 f(0)-\frac{D}{\rho_\star}-\frac{c}{2H}(R^2-r^2)
 \le\min_{\vecu\in P,\ \norm\vecu\le R} f(\vecu)\le f(\vecd).
\]
The lower bound holds also for $R<r$, when $\vecd$ lies outside the comparison ball.

\begin{proof}[Deduction of Theorem~\ref{thm:main}]
Translate the start to the origin and set $N=k$ and $\tau=1$ in Proposition~\ref{thm:strong}. At $R=r_k$ the correction in \eqref{eq:affine} vanishes, giving \eqref{eq:ratio}. Section~\ref{sec:sharp} establishes sharpness, and Section~\ref{sec:proof} proves the proposition.\qed
\end{proof}
For $N>1$ and $0<\tau<1$, replacing $L$ by $L/\tau$ in
Theorem~\ref{thm:main} would reduce every stepsize to $\tau/L$.
Proposition~\ref{thm:strong} allows us to shorten the final step while leaving the first $N-1$ steps unchanged.

\subsection{A same-radius guarantee for variable stepsizes}\label{sec:baseline}
Motivated by spectral projected gradient methods~\cite{Birgin2000},
we now allow the stepsize to vary at every iteration.
As long as $0<h_i\le1/L$ for all $i$, the additional decrease
available at the attained radius is at most the decrease already
achieved.

\begin{proposition}[Variable stepsizes]\label{prop:baseline}
Under the assumptions on $P$ and $f$ in Theorem~\ref{thm:main},
let $\vecx_0=0\in P$ and take $N\ge1$ projected gradient steps
with arbitrary stepsizes $0<h_i\le1/L$ for $0\le i<N$. Then
$D_N\ge\tfrac12 D^\star(r_N)$.
\end{proposition}
\begin{proof}
Write $\vecd=\vecx_N$ and $H=\sum_{i<N}h_i$.
For $\vecx,\vecu\in P$ and
$0<h\le1/L$, let $\vecx^+=\Pi_P(\vecx-h\nabla f(\vecx))$.
Convexity, smoothness and projection optimality give the
proximal gradient inequality~\cite[Theorem~10.16]{Beck2017}
\begin{align*}
f(\vecx^+)-f(\vecu)
&\le\ip{\nabla f(\vecx)}{\vecx^+-\vecu}+\frac L2\norm{\vecx^+-\vecx}^2\\
&\le\frac{\norm{\vecx-\vecu}^2-\norm{\vecx^+-\vecu}^2}{2h}
-\frac{1-Lh}{2h}\norm{\vecx^+-\vecx}^2.
\end{align*}
Taking $\vecu=\vecx$ shows that the objective values are
nonincreasing. Now fix $\vecu\in P$, multiply the inequality
at step $i$ by $h_i$ and sum over $0\le i<N$. Monotonicity
of the objective values and cancellation of the intermediate
squared distances give
\begin{equation}\label{eq:baselinegap}
f(\vecd)-f(\vecu)\le\frac{\norm \vecu^2-\norm{\vecd-\vecu}^2}{2H}
\le\frac{\norm \vecu^2}{2H}.
\end{equation}
To bound the displacement, take $\vecu=\vecx$ at each step
and sum the resulting descent inequalities. Weighted
Cauchy--Schwarz then gives
\[
D_N\ge\frac12\sum_{i<N}\frac{\norm{\vecx_{i+1}-\vecx_i}^2}{h_i},
 \qquad
 \norm{\vecd}^2\le H\sum_{i<N}\frac{\norm{\vecx_{i+1}-\vecx_i}^2}{h_i}
 \le 2HD_N.
\]
Let $\vecu^\star$ minimize $f$ over $P\cap\ball(0,r_N)$.
Since $\norm{\vecu^\star}\le r_N=\norm{\vecd}$,
\eqref{eq:baselinegap} yields
\[
 D^\star(r_N)-D_N=f(\vecd)-f(\vecu^\star)
 \le\frac{\norm{\vecu^\star}^2}{2H}
 \le\frac{\norm{\vecd}^2}{2H}\le D_N .
\]
This proves the claim.\qed
\end{proof}

The first inequality in \eqref{eq:baselinegap} is the Euclidean
case of the mirror descent bound of
Paik et al.~\cite[Theorem~2]{PaikEtAl2026}. For lower-dimensional
$P$, one can work in its affine hull, since the orthogonal
component of the gradient does not affect the projection.
For a single unconstrained step, see
Ji et al.~\cite[Lemma~2, Eq.~(6)]{Ji2020}.

Even when $\norm{\vecu}=\norm{\vecd}>0$, the distance
$\norm{\vecd-\vecu}$ in \eqref{eq:baselinegap} still depends
on the angle between the two vectors. In \eqref{eq:strong}
both distances are measured from the starting point, so the
correction vanishes for every such pair.
\subsection{Sharpness for fixed-step PGD and uniqueness of the slope}\label{sec:sharp}

We return to PGD with fixed stepsize $1/L$. The same quadratic
that attains equality in \eqref{eq:ratio} also determines the
coefficient of $(R^2-r^2)/H$ in \eqref{eq:affine} when we
retain the sharp factor $\rho_\star$.

\begin{figure}[tbp]
\centering
\includegraphics[width=\linewidth]{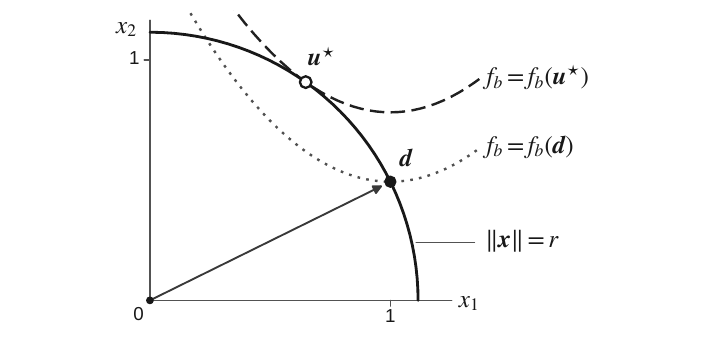}
\caption{One-step equality instance in the first quadrant, with $t=c$ in \eqref{eq:bchoice}. The dotted level curve crosses the comparison circle at the gradient step $\vecd$ (filled point). The dashed level curve is tangent at the ball minimizer $\vecu^\star$ (open point). Since $\partial_2 f_b=-b<0$, the higher curve has the lower objective value}\label{fig:equality}
\end{figure}

Consider the unconstrained quadratic
\begin{equation}\label{eq:example}
f_b(x_1,x_2)=\tfrac12 x_1^2-x_1-bx_2,\qquad b>0,
\end{equation}
with $P=\R^2$ and $L=1$. One step from zero gives $\vecd=(1,b)$, so
\[
r^2=1+b^2,\qquad D=f_b(0)-f_b(\vecd)=\tfrac12+b^2.
\]
Since $\partial_2 f_b=-b<0$, every minimizer on $\ball(0,r)$ lies on the sphere. The origin is strictly feasible. The optimality conditions for the constraint $(\norm{\vecu}^2-r^2)/2\le0$ therefore give $\nabla f_b(\vecu^\star)+t\vecu^\star=0$ with $t>0$. Thus
\begin{equation}\label{eq:sharpKKT}
\vecu^\star=\left(\frac1{1+t},\frac bt\right),\qquad
\frac1{(1+t)^2}+\frac{b^2}{t^2}=1+b^2,
\end{equation}
which forces $t<1$. On $(0,1)$ the radius equation is equivalent to
\begin{equation}\label{eq:bchoice}
b^2=\frac{t^3(t+2)}{(1-t)(1+t)^3}.
\end{equation}
At the gradient step and the ball minimizer, respectively, the decreases are
\[
D=\frac12+b^2,\qquad
D^\star(r)=\frac1{1+t}+\frac{b^2}{t}-\frac1{2(1+t)^2}.
\]
Conversely, each $t\in(0,1)$ and the positive $b$ defined by \eqref{eq:bchoice} satisfy the radius identity. The matrix $\nabla^2f_b+t\matrixI$ is positive definite, so the displayed comparison point is the unique ball minimizer. Substitution yields
\begin{equation}\label{eq:Rt}
\chi(t)=\frac{D}{D^\star(r)}=\frac{t^4+2t^3+2t+1}{3t^2+2t+1},\qquad
\chi'(t)=\frac{6t(1+t)(t^3+t^2+t-1)}{(3t^2+2t+1)^2}.
\end{equation}
Since $t^3+t^2+t-1$ is strictly increasing on $(0,1)$, $\chi$ is minimized at $t=c$. Reducing by $c^3+c^2+c=1$ gives $\chi(c)=c+c^2=\rho$. Thus no larger factor can hold uniformly. Figure~\ref{fig:equality} shows the two points at equality.

The same example fixes the coefficient in \eqref{eq:affine}. Keep $\rho=\rho_\star$ and replace $c/2$ by a universal constant $a$. Here $H=1$. At $t=c$, taking $R=\norm{\vecu}$ shows that
$G(\vecu)=D/\rho+a(\norm{\vecu}^2-r^2)-[f_b(0)-f_b(\vecu)]$
is nonnegative everywhere and vanishes at $\vecu^\star$. By \eqref{eq:sharpKKT}, $0=\nabla G(\vecu^\star)=(2a-c)\vecu^\star$, forcing $a=c/2$. This argument needs radii on both sides of $r$.

Equality persists if a global minimizer is required. Restrict $f_b$ to $\ball(0,R)$ for any $R>r$, or add $\tfrac12\max\{x_2-R,0\}^2$ on $\R^2$. Both changes preserve the first step and the comparison problem. In the second case the gradient remains $1$-Lipschitz and the minimizer is $(1,R+b)$. Even on $\R^2$ with positive definite Hessian, the infimum is $\rho$. Adding $\epsilon x_2^2/2$ to $f_b$ for $0<\epsilon\le1$ leaves $L=1$ and the step unchanged, and perturbs values on the ball by at most $\epsilon r^2/2$. The condition number grows as $1/\epsilon$.

\subsection{Small steps at fixed elapsed time}\label{sec:flow}

Can a sufficiently small fixed stepsize $h$ make the same-radius
ratio arbitrarily close to one at every iteration? To examine
this question we let $h\downarrow0$ while $kh\to s>0$.
This leads to a comparison between the gradient flow and the
path of minimizers over balls centered at the starting point.
Related comparisons with regularization paths arise in the
study of gradient flow~\cite{Suggala2018}, least-squares
risk~\cite{Ali2019} and regularization path
computation~\cite{ZhuLiu2021}.

For the quadratic in Section~\ref{sec:sharp}, a tangential
descent direction exists at every positive time along the
flow, just as it does after the first full step.

\begin{remark}[A strict gap in the gradient-flow limit]\label{rem:flow}
Fix $b>0$ in \eqref{eq:example}. The gradient flow of $f_b$
from the origin is $\vecx(s)=(1-\mathrm e^{-s},bs)$. For every
$s>0$,
\[
 0<f_b(0)-f_b(\vecx(s))<D^\star(\norm{\vecx(s)}).
\]
Consequently, a same-radius guarantee for gradient descent
that holds uniformly over all iteration indices cannot tend
to one as the fixed stepsize tends to zero.
\end{remark}
\begin{proof}
The decrease at time $s$ is $b^2s+(1-\mathrm e^{-2s})/2>0$.
The vector $\vecv(s)=(-bs,1-\mathrm e^{-s})$ is tangent to the
circle through $\vecx(s)$ centered at the origin, and
\[
 \ip{\nabla f_b(\vecx(s))}{\vecv(s)}
 =b\bigl[(1+s)\mathrm e^{-s}-1\bigr]<0
\]
since $\mathrm e^s>1+s$. Thus $\vecx(s)$ cannot minimize $f_b$
on its comparison ball.

With fixed stepsize $h\in(0,1)$, gradient descent gives
\begin{equation}\label{eq:flowdiscrete}
 \vecx_k=\bigl(1-(1-h)^k,bkh\bigr).
\end{equation}
Fix $s>0$ and let $k_h=\lfloor s/h\rfloor$. Then
$\vecx_{k_h}\to\vecx(s)$ as $h\downarrow0$. The minimum
$m(r)=\min_{\norm{\vecv}\le1}f_b(r\vecv)$ depends continuously
on $r$ by uniform continuity of $f_b$ on bounded balls. Hence
\[
 \mathcal R_0(\vecx_{k_h})\longrightarrow
 \mathcal R_0(\vecx(s))<1\qquad (h\downarrow0).
\]
Since $k_h\to\infty$, this rules out convergence to one
uniformly in $k$.\qed
\end{proof}

The limit is unchanged if we prescribe the radius
$\Delta=\norm{\vecx(s)}$ and shorten the crossing step to end
on the sphere. Let $j_h$ be the first index with
$\norm{\vecx_{j_h}}\ge\Delta$. Both $\norm{\vecx(s)}$ and
$\norm{\vecx_k}$ are strictly increasing in $s$ and $k$,
respectively. For $0<\delta<s$, convergence at $s\pm\delta$
therefore gives
\[
 \lfloor(s-\delta)/h\rfloor<j_h\le\lfloor(s+\delta)/h\rfloor
\]
for all sufficiently small $h$. Thus $hj_h\to s$. By
\eqref{eq:flowdiscrete}, both $\vecx_{j_h-1}$ and $\vecx_{j_h}$
tend to $\vecx(s)$. In this unconstrained example the shortened
step ends on the segment joining these two points, so its
endpoint has the same limit.

\section{Proof of the signed comparison inequality}\label{sec:proof}
A single update requires only three smooth convex interpolation inequalities. For $N\ge2$ the proof has three steps. First, we weight the interpolation inequalities to cancel all intermediate function values. The contributions from the projection normals are nonnegative (Lemma~\ref{lem:chain}). Second, completing squares leaves a single negative term $-\beta\norm{\sum_{i<N}\vect_i}^2$, where $\vect_i$ is the increment of a rescaled displacement from the comparison point. Third, a lower bound on the weighted gradient variance and the Cauchy--Schwarz inequality reduce control of this term to a scalar test (Lemma~\ref{lem:scalar}). The cases $N=2$ and $N\ge3$ first diverge in the choice of variance bound.

The proof follows the performance estimation approach \cite{Drori2014}, combining smooth convex interpolation \cite{Taylor2017a} and projection optimality \cite{Taylor2017b}. Related results include exact rates for proximal gradient with a strongly convex smooth term \cite{Taylor2018}. While PEPit \cite{Goujaud2024} automates such searches for fixed horizons, we give explicit weights for every trajectory length.

We repeatedly use the bounds
\begin{equation}\label{eq:rootbounds}
\frac{543}{1000}<c<\frac{68}{125}<\frac59,\qquad \rho>\frac45,
\end{equation}
which follow by evaluating $t^3+t^2+t-1$ at the rational endpoints.

For a convex function $f$ with $1$-Lipschitz gradient, smooth convex interpolation \cite{Taylor2017a} gives
\begin{equation}\label{eq:interpolation}
f(\vecv)\ge f(\vecw)+\ip{\nabla f(\vecw)}{\vecv-\vecw}
+\tfrac12\norm{\nabla f(\vecv)-\nabla f(\vecw)}^2.
\end{equation}
Indeed, $h(\vecx)=f(\vecx)-\ip{\nabla f(\vecw)}\vecx$ is minimized at $\vecw$. Thus $h(\vecw)\le h(\vecv-\nabla h(\vecv))\le h(\vecv)-\norm{\nabla h(\vecv)}^2/2$. The trial point $\vecv-\nabla h(\vecv)$ can lie outside $P$, which explains the global smoothness assumption.

For $\vecx\in P$ write $N_P(\vecx)=\{\vecn:\ip{\vecn}{\vecv-\vecx}\le0\ \text{for all }\vecv\in P\}$, and set $N_P(\vecx)=\varnothing$ outside $P$. The projection characterization \cite[Theorem~3.16]{Bauschke2017} gives
\begin{equation}\label{eq:projectionnormal}
\vecy=\Pi_P(\vecv)\quad\Longleftrightarrow\quad \vecv-\vecy\in N_P(\vecy).
\end{equation}
For an update $\vecy=\Pi_P(\vecx-h\nabla f(\vecx))$ with $\vecx\in P$ and $0<h\le1/L$, this condition and smoothness imply
\begin{equation}\label{eq:descent}
f(\vecx)-f(\vecy)\ge\left(\frac1h-\frac L2\right)\norm{\vecy-\vecx}^2
\ge\frac1{2h}\norm{\vecy-\vecx}^2.
\end{equation}
Indeed, testing the normal condition at $\vecx$ gives
$\ip{\nabla f(\vecx)}{\vecy-\vecx}\le-\norm{\vecy-\vecx}^2/h$.
Consequently every nonzero step decreases $f$ strictly. A zero step is equivalent to $-\nabla f(\vecx)\in N_P(\vecx)$, the optimality condition for minimizing $f$ over $P$.

\subsection{One projected step}
\begin{lemma}[One-step comparison]\label{lem:one}
Proposition~\ref{thm:strong} holds for $N=1$.
\end{lemma}
\begin{proof}
First consider an unconstrained step. Let $h$ be convex and $1$-smooth, and set $\vecg=\nabla h(0)$, $\vecd=-\vecg$, $\vecb=\nabla h(\vecd)$, and $\vecz=\nabla h(\vecu)$. Applying \eqref{eq:interpolation} to the ordered pairs $(0,\vecd),(\vecu,0),(\vecu,\vecd)$ gives
\begin{align*}
h(0)-h(\vecd)&\ge\ip \vecg \vecb+\tfrac12\norm{\vecg-\vecb}^2,\\
h(\vecu)-h(0)&\ge\ip \vecg \vecu+\tfrac12\norm{\vecz-\vecg}^2,\\
h(\vecu)-h(\vecd)&\ge\ip \vecb{\vecu+\vecg}+\tfrac12\norm{\vecz-\vecb}^2.
\end{align*}
The weighted sum on the left equals $h(0)-h(\vecd)-\rho[h(0)-h(\vecu)]$ if the multipliers are $1-p,\rho-p,p$. To choose $p$, consider the quadratic form obtained by subtracting $\lambda(\norm{\vecg}^2-\norm{\vecu}^2)$ from the weighted right-hand side. We seek a form that is nonnegative for all values of its vector arguments. In the example of Section~\ref{sec:sharp} at $t=c$, all three interpolation inequalities hold with equality, and the form vanishes at $\vecu^\star$. Its derivative with respect to $\vecb$ must therefore vanish there. This derivative is
\[
 \vecb+p(\vecu+\vecg-\vecz).
\]
Its second component at equality is $-b+pb/c$, forcing $p=c$. The resulting multipliers $1-c,c^2,c$ are positive. Denote the weighted right-hand side by $S$. Expanding gives
\begin{align*}
S={}&\frac{1-c+c^2}{2}\norm \vecg^2+\frac12\norm \vecb^2+\frac{c+c^2}{2}\norm \vecz^2\\
&+c\ip \vecg \vecb-c^2\ip \vecg \vecz+c^2\ip \vecg \vecu-c\ip \vecb \vecz+c\ip \vecb \vecu.
\end{align*}
This quadratic expression has the exact decomposition
\begin{equation}\label{eq:squares}
S=\lambda(\norm \vecg^2-\norm \vecu^2)
+\tfrac12\norm{\vecb+c\vecg-c\vecz+c\vecu}^2+\tfrac c2\norm{\vecz+c\vecu}^2.
\end{equation}
The total coefficient of $\norm \vecu^2$ on the right is
$(c^2+c^3)/2-(1-c)/2=0$. The $\vecz$--$\vecu$ cross terms cancel. Since $\norm \vecg=\norm \vecd$, dropping the two squares proves the unprojected assertion.

To include the projection, absorb its normal vector into a linear perturbation of the objective. Set $F=(\tau/L)f$ and
\[
\vecn=-(\tau/L)\nabla f(0)-\vecd\in N_P(\vecd),\qquad h(\vecx)=F(\vecx)+\ip \vecn \vecx.
\]
Then $h$ is convex and $1$-smooth, and $-\nabla h(0)=\vecd$. Applying the preceding result and removing the linear perturbation yields
\begin{align*}
F(0)-F(\vecd)-\rho[F(0)-F(\vecu)]
&\ge\lambda(\norm \vecd^2-\norm \vecu^2)\\
&\quad +(1-\rho)\ip \vecn \vecd+\rho\ip \vecn{\vecd-\vecu}.
\end{align*}
Both inner products are nonnegative because $0,\vecu\in P$. Dividing by $\tau/L$ gives \eqref{eq:strong} with $T=\tau$.
\qed\end{proof}

\subsection{Weights for a sequence of projected steps}
For $N\ge2$ replace $f$ by $f/L$, using $f$ for the normalized objective until we restore the original scale. The points in \eqref{eq:iteration} are unchanged, the gradient is now $1$-Lipschitz, and the stepsizes are $\eta_0=\cdots=\eta_{N-2}=1$ and $\eta_{N-1}=\tau$. Recall that $\vecx_0=0$ and $T=N-1+\tau$.

We assign a weight $w_i$ to the inequality for each pair $(\vecx_i,\vecx_{i+1})$, $0\le i<N$, and a weight $a_i$ to the inequality for each pair $(\vecu,\vecx_i)$, $0\le i\le N$. Cancellation of the intermediate function values requires $a_i=w_i-w_{i-1}$ for $1\le i<N$. The desired coefficients of $f(0)$ and $f(\vecx_N)$ are $1-\rho=c^3$ and $-1$, respectively.

The choice of weights is guided by a second cancellation. Write $\vecy_i=(\vecx_i-\vecu)/\ell_i$ with $\ell_i-\ell_{i+1}=\eta_i$. In Lemma~\ref{lem:chain} we match the mixed terms by imposing $w_i\ell_i=B_{i+1}\ell_{i+1}$. The interior coefficients of $\norm{\vecy_i}^2$ then cancel if $(B_{i+1}-B_i)\ell_i\ell_{i+1}/\eta_i$ has a common value $K$. Equivalently, $B_i-K/\ell_i$ is constant. Matching the terminal coefficient in \eqref{eq:geom} gives $-c$ for this constant. The conditions $B_0=c^3$ and $B_N=1$ then determine $\ell_0$ and $K$. With $S_0=0$, set
\begin{equation}\label{eq:weights}
\begin{aligned}
S_i&=\sum_{k<i}\eta_k,&\ell_i&=T/c-S_i,&K&=(1+c^2)T,\\
B_i&=K/\ell_i-c,&\nu_i&=\frac{K}{\ell_i\ell_{i+1}},&
w_i&=\frac{K-c\ell_{i+1}}{\ell_i},\\
a_0&=w_0-c^3,&a_i&=w_i-w_{i-1}\ (1\le i<N),&a_N&=1-w_{N-1}.
\end{aligned}
\end{equation}
These definitions give
\begin{equation}\label{eq:weightids}
\begin{gathered}
B_0=c^3,\quad B_N=1,\quad B_{i+1}-B_i=\eta_i\nu_i,\quad
w_i\ell_i=B_{i+1}\ell_{i+1},\\
\sum_{i=0}^Na_i=\rho,\qquad a_0=c^2/T,\qquad a_N=\tau/\ell_{N-1}.
\end{gathered}
\end{equation}
All scales are positive since $\ell_i\ge\ell_N=T(c^{-1}-1)=\rho T>0$. Also
$K-c\ell_i=c^2T+cS_i>0$, hence $B_i>0$ and $w_i>0$.
The endpoint identities use $c+c^2=\rho$, $(1+c)\rho=1+c^2$ and $\ell_N=\rho T$. The difference formula uses $\ell_i-\ell_{i+1}=\eta_i$. All comparison weights $a_i$ are positive. For interior full steps, $w_i=(K+c)/\ell_i-c$ increases with $i$. For the last difference, writing $R=\rho T$ gives
\[
w_{N-1}-w_{N-2}=\frac{R+c\tau(R+\tau)}{(R+\tau)(R+1+\tau)}>0.
\]
The endpoint signs follow from \eqref{eq:weightids}, where $a_0=c\eta_0/\ell_0=c^2/T$ uses $N\ge2$.

\subsection{Weighted interpolation and the projection terms}
\begin{lemma}[Weighted interpolation]\label{lem:chain}
Fix $\vecu\in P$. Put $\vecg_i=\nabla f(\vecx_i)$, $\vecz=\nabla f(\vecu)$, and
\[
\vecn_i=\vecx_i-\eta_i \vecg_i-\vecx_{i+1}\in N_P(\vecx_{i+1}).
\]
Define
\begin{equation}\label{eq:chaincoeff}
\begin{aligned}
\vect_i&=\frac{\vecx_{i+1}-\vecu}{\ell_{i+1}}-\frac{\vecx_i-\vecu}{\ell_i},&\vecdelta_i&=\vecg_i-\vecg_{i+1},\\
\beta&=\frac{T(1-c)^2}{2c^2},&R_i&=\left(\frac{B_i}{\eta_i}+\frac{\nu_i}{2}\right)\ell_i\ell_{i+1},\\
h_i&=R_i-\frac{w_i\ell_i^2}{2}.&&
\end{aligned}
\end{equation}
Then
\begin{align}\label{eq:chain}
&f(0)-f(\vecd)-\rho[f(0)-f(\vecu)]-\frac\lambda T(\norm \vecd^2-\norm \vecu^2)\notag\\
&\quad\ge\sum_{i<N}\left\{\frac{w_i}{2}\norm{\vecdelta_i}^2+w_i\ell_i\ip{\vecdelta_i}{\vect_i}+R_i\norm{\vect_i}^2\right\}\notag\\
&\qquad+\frac12\sum_{i=0}^Na_i\norm{\vecz-\vecg_i}^2-\beta\left\lVert\sum_{i<N}\vect_i\right\rVert^2.
\end{align}
Moreover,
\begin{equation}\label{eq:hi}
h_i=\frac{2-\eta_i}{2\eta_i}\ell_{i+1}(K-c\ell_i)+\frac{1-\eta_i}{2}K>0.
\end{equation}
\end{lemma}
\begin{proof}
Write $\vecy_i=(\vecx_i-\vecu)/\ell_i$, $\vece_i=\vecx_i-\vecx_{i+1}$, and $\vecphi_i=\vecx_i-\vecu$. Thus
\[
\vect_i=\vecy_{i+1}-\vecy_i,\quad \vece_i=\ell_i \vecy_i-\ell_{i+1}\vecy_{i+1},\quad \eta_i \vecg_i+\vecn_i=\vece_i.
\]
Multiply the interpolation inequalities
\[
f(\vecx_i)-f(\vecx_{i+1})\ge\ip{\vece_i}{\vecg_{i+1}}+\tfrac12\norm{\vecdelta_i}^2,
\qquad f(\vecu)-f(\vecx_i)\ge-\ip{\vecg_i}{\vecphi_i}+\tfrac12\norm{\vecz-\vecg_i}^2
\]
by $w_i$ and $a_i$, respectively, and sum over $0\le i<N$ and $0\le i\le N$, respectively. Each interior value $f(\vecx_i)$ has coefficient $w_i-w_{i-1}-a_i=0$. The endpoint coefficients are $w_0-a_0=c^3=1-\rho$ and $-w_{N-1}-a_N=-1$, and the coefficient of $f(\vecu)$ is $\sum_{i=0}^N a_i=\rho$. The left-hand side is therefore $f(0)-f(\vecd)-\rho[f(0)-f(\vecu)]$.

The linear part of the right-hand side is
\[
\mathcal L=\sum_{i<N}w_i\ip{\vece_i}{\vecg_{i+1}}-\sum_{i=0}^Na_i\ip{\vecg_i}{\vecphi_i}.
\]
For the summation by parts, extend the weights by $w_{-1}=B_0$ and $w_N=B_N$. Then $a_i=w_i-w_{i-1}$ at both endpoints as well as in the interior. Using $\vece_i=\vecphi_i-\vecphi_{i+1}$ gives
\[
 \mathcal L=B_0\ip{\vecg_0}{\vecphi_0}-B_N\ip{\vecg_N}{\vecphi_N}
             -\sum_{i<N} w_i\ip{\vecdelta_i}{\vecphi_i}.
\]
By the definition of $\vect_i$ and \eqref{eq:weightids},
\[
 w_i(\vecphi_i+\ell_i\vect_i)
 =\frac{w_i\ell_i}{\ell_{i+1}}\vecphi_{i+1}=B_{i+1}\vecphi_{i+1}.
\]
Subtracting the mixed terms and using $\vecdelta_i=\vecg_i-\vecg_{i+1}$ now yields
\begin{align}\label{eq:parts}
\mathcal L-\sum_{i<N}w_i\ell_i\ip{\vecdelta_i}{\vect_i}
&=\sum_{i<N}\ip{\vecg_i}{B_i\vecphi_i-B_{i+1}\vecphi_{i+1}}\notag\\
&=\mathcal N+\mathcal G,
\end{align}
where
\begin{align*}
\mathcal N&=\sum_{i<N}\left\{\frac{B_i}{\eta_i}\ip{\vecn_i}{\vecx_{i+1}-\vecx_i}+\nu_i\ip{\vecn_i}{\vecx_{i+1}-\vecu}\right\},\\
\mathcal G&=\sum_{i<N}\left\{\frac{B_i}{\eta_i}\norm{\vece_i}^2-\nu_i\ip{\vece_i}{\vecphi_{i+1}}\right\}.
\end{align*}
Here $\mathcal N\ge0$, since $\vecn_i\in N_P(\vecx_{i+1})$ and both $\vecx_i$ and $\vecu$ are feasible. Subtract $R_i\norm{\vect_i}^2$ from the $i$th summand of $\mathcal G$ and insert $\vece_i=\ell_i \vecy_i-\ell_{i+1}\vecy_{i+1}$ and $\vect_i=\vecy_{i+1}-\vecy_i$. The coefficient of $\ip{\vecy_i}{\vecy_{i+1}}$ is
$-2B_i\ell_i\ell_{i+1}/\eta_i-\nu_i\ell_i\ell_{i+1}+2R_i=0$.
The coefficient of $\norm{\vecy_i}^2$ is $B_i\ell_i-K/2$. Computing the other coefficient in the same way gives
\begin{align*}
&\frac{B_i}{\eta_i}\norm{\vece_i}^2-\nu_i\ip{\vece_i}{\vecphi_{i+1}}-R_i\norm{\vect_i}^2\\
&\qquad=\frac{(B_i-c)\ell_i}{2}\norm{\vecy_i}^2
-\frac{(B_{i+1}-c)\ell_{i+1}}2\norm{\vecy_{i+1}}^2.
\end{align*}
Consequently, summation gives the endpoint formula
\[
\mathcal G=\sum_{i<N}R_i\norm{\vect_i}^2
+\frac{(B_0-c)\ell_0}{2}\norm{\vecy_0}^2
-\frac{(B_N-c)\ell_N}{2}\norm{\vecy_N}^2.
\]
Use $\ell_0=T/c$, $\ell_N=\rho T$, $\vecy_0=-\vecu/\ell_0$, and $\vecd=\ell_N\vecy_N-\ell_0\vecy_0$ to obtain
\begin{equation}\label{eq:geom}
\mathcal G=\frac\lambda T(\norm \vecd^2-\norm \vecu^2)+\sum_{i<N}R_i\norm{\vect_i}^2-\beta\norm{\vecy_N-\vecy_0}^2.
\end{equation}
Matching the terminal coefficient $-\ell_N+K/2$ with $\lambda\ell_N^2/T-\beta=-\lambda\ell_N$ requires $K/\ell_N=1+c$, as anticipated in the choice of weights. The endpoint identities are
\[
\beta=\frac{\lambda\ell_0\ell_N}{T},\quad
\frac{(B_0-c)\ell_0}{2}=-\beta,\quad
-\frac{(B_N-c)\ell_N}{2}=\frac{\lambda\ell_N^2}{T}-\beta.
\]
Combining \eqref{eq:parts}--\eqref{eq:geom} with the squared-gradient terms proves \eqref{eq:chain}. For the last identity, write
\[
 R_i=(K-c\ell_i)\ell_{i+1}/\eta_i+K/2,\qquad
 w_i\ell_i^2=(K-c\ell_{i+1})\ell_i.
\]
 Substitution and $\ell_i-\ell_{i+1}=\eta_i$ give \eqref{eq:hi}. Both factors in its first term are strictly positive and the second term is nonnegative.
\qed\end{proof}

\subsection{Reduction to a scalar inequality}
In \eqref{eq:chain} the contribution of each individual step can be written as
\[
 \frac{w_i}{2}\norm{\vecdelta_i+\ell_i\vect_i}^2+h_i\norm{\vect_i}^2 .
\]
Since $h_i>0$, only $-\beta\norm{\sum_i\vect_i}^2$ can be negative. The next lemma uses the weighted gradient variance to control this term. Its scalar condition is sufficient for any variance bound of the indicated form.
\begin{lemma}[Scalar reduction]\label{lem:scalar}
Suppose $\kappa>0$, $q_i\in\R$, and $\omega_i\ge0$ satisfy
\begin{equation}\label{eq:variancehyp}
\sum_{i=0}^Na_i\norm{\vecz-\vecg_i}^2\ge\kappa\norm{\sum_{i<N}q_i\vecdelta_i}^2+\sum_{i<N}\omega_i\norm{\vecdelta_i}^2.
\end{equation}
Define
\[
W_i=w_i+\omega_i,\quad L_i=\frac{w_i\ell_i}{W_i},\quad
H_i=R_i-\frac{w_i^2\ell_i^2}{2W_i},\quad U=\sum_{i<N}\frac{q_i^2}{W_i}.
\]
Then $H_i\ge h_i>0$. The right-hand side of \eqref{eq:chain} is nonnegative if there exists $s\in\R$ such that
\begin{equation}\label{eq:scalar}
\beta\left\{\sum_{i<N}\frac{(1-sq_iL_i)^2}{H_i}+2s^2(\kappa^{-1}+U)\right\}\le1.
\end{equation}
\end{lemma}
\begin{proof}
Let $E$ be the right-hand side of \eqref{eq:chain} before subtracting $\beta\norm{\sum_i \vect_i}^2$. Since $W_i\ge w_i>0$, we have $H_i\ge h_i>0$. Completing squares using \eqref{eq:variancehyp} gives
\begin{equation}\label{eq:elimination}
 E\ge \sum_i H_i\norm{\vect_i}^2
       +\frac12\sum_i W_i\norm{\vecdelta_i+L_i\vect_i}^2
       +\frac\kappa2\norm{\sum_i q_i\vecdelta_i}^2 .
\end{equation}
For each $s\in\R$, the sum of interest admits the decomposition
\[
 \sum_i\vect_i
 =\sum_i(1-sq_iL_i)\vect_i
    +s\sum_i q_i(\vecdelta_i+L_i\vect_i)-s\sum_iq_i\vecdelta_i .
\]
Weighted Cauchy--Schwarz with the coefficients in \eqref{eq:elimination} yields
\[
 \norm{\sum_i\vect_i}^2\le
 \left\{\sum_i\frac{(1-sq_iL_i)^2}{H_i}+2s^2(U+\kappa^{-1})\right\}E.
\]
Multiplying by $\beta$ and applying \eqref{eq:scalar} proves the assertion.
\qed\end{proof}
\begin{lemma}[Two steps]\label{lem:two}
Proposition~\ref{thm:strong} holds for $N=2$.
\end{lemma}
\begin{proof}
Put $A=a_1+a_2$, $p=a_2/A$, and $\bar \vecg=(1-p)\vecg_1+p\vecg_2$. Let $\widetilde \vecg=(a_0\vecg_0+A\bar \vecg)/(a_0+A)$. Completing squares first within the last pair and then between the pair and $\vecg_0$ gives the exact identity
\begin{align*}
\sum_{i=0}^2a_i\norm{\vecz-\vecg_i}^2
={}&(a_0+A)\norm{\vecz-\widetilde \vecg}^2
+\frac{a_0A}{a_0+A}\norm{\vecg_0-\bar \vecg}^2\\
&+\frac{a_1a_2}{A}\norm{\vecg_1-\vecg_2}^2.
\end{align*}
Drop the first term and retain the variance of the last pair. Since $\vecg_0-\bar \vecg=\vecdelta_0+p\vecdelta_1$, apply Lemma~\ref{lem:scalar} with
\[
\kappa=\frac{a_0A}{a_0+A},\quad(q_0,q_1)=(1,p),\quad
(\omega_0,\omega_1)=(0,a_1a_2/A),\quad s=\frac{c}{(1+c)T}.
\]
The left-hand side $\mathcal E(\tau)$ of \eqref{eq:scalar} satisfies
$1-\mathcal E(\tau)=\tau \mathcal Q(\tau)/\mathcal D(\tau)>0$. Appendix~\ref{app:two} provides the polynomials and their positivity certificate. Lemmas~\ref{lem:chain} and \ref{lem:scalar} give the normalized comparison. Multiplying by $L$ restores \eqref{eq:strong}.
\qed\end{proof}

For $N\ge3$ the variance of the last pair can be dropped, so we take $\omega_i=0$. The three estimates below control the full steps preceding the last update, the variance coefficient, and the terminal step, respectively.
\begin{lemma}[Uniform scalar estimates]\label{lem:uniform}
Let $M=N-1\ge2$, $T=M+\tau$, $\varepsilon=1/T$, and $y=\tau/T$. Set
\[
A=a_M+a_N,\quad p=a_N/A,\quad q_i=1\ (i<M),\quad q_M=p,
\quad U=\sum_{i=0}^M q_i^2/w_i.
\]
Then
\begin{align}
\frac1M\sum_{i<M}\frac{(1-(c^{-1}-i/T)/4)^2}{(c^{-1}-i/T-\varepsilon)(c+i/T)}
&\le\frac12-\frac{3y}{8},\label{eq:mean}\\
\frac UT&\le\frac{13+7c+5c^2}{6},\label{eq:U}\\
\frac{T^2(1-p\ell_M/(4T))^2}{h_M}&\le\frac{27}{10}\tau.\label{eq:last}
\end{align}
\end{lemma}
The proof, including the convexity and endpoint estimates, is in Appendix~\ref{app:uniform}.

\subsection{Completion of the proof and the gap after the first step}
\begin{proof}[Proposition~\ref{thm:strong}]
Lemmas~\ref{lem:one} and \ref{lem:two} cover $N=1,2$. For $M=N-1\ge2$, put $\bar \vecg=(1-p)\vecg_M+p\vecg_N$ and $\kappa=a_0A/(a_0+A)$. Retain the three terms with indices $0,M,N$ in the weighted sum in \eqref{eq:variancehyp}. The variance decomposition from Lemma~\ref{lem:two} bounds that sum below by $\kappa\norm{\vecg_0-\bar \vecg}^2$. Since $\vecg_0-\bar \vecg=\sum_{i<M}\vecdelta_i+p\vecdelta_M$, this is \eqref{eq:variancehyp} with the coefficients $q_i$ of Lemma~\ref{lem:uniform} and $\omega_i=0$. The weights give $a_0=c^2/T$ and $A=[1+(1+c)\tau]/(\rho T+1+\tau)$. Therefore
\[
\kappa^{-1}=a_0^{-1}+A^{-1}
=Tc^{-2}+\frac{\rho T+1+\tau}{1+(1+c)\tau}
\le T(c^{-2}+\rho)+1.
\]
The last inequality uses $(1+c)(\rho T+1)\ge1$.

Apply Lemma~\ref{lem:scalar} with $s=1/(4T)$. Then $L_i=\ell_i$, $H_i=h_i$, and, for $i<M$,
\[
h_i=\frac{cT^2}{2}(c^{-1}-i/T-\varepsilon)(c+i/T).
\]
Let $b_0=(1-c)^2/(2c^2)$, so that $\beta=b_0T$. The three contributions to the scalar test can now be bounded individually. The interior terms satisfy
\[
\beta\sum_{i<M}\frac{(1-\ell_i/(4T))^2}{h_i}
\le\frac{2b_0}{c}\frac MT\left(\frac12-\frac{3y}{8}\right).
\]
The exceptional final term is at most $b_0(27/10)y$ by \eqref{eq:last}. The variance contribution is
\[
2\beta s^2(\kappa^{-1}+U)
\le\frac{b_0}{8}\left[c^{-2}+\rho+\frac{13+7c+5c^2}{6}+\varepsilon\right].
\]
Since $M/T=1-y$, their sum is at most
\begin{equation}\label{eq:finalbound}
b_0\left[\frac2c\left(\frac12-\frac{3y}{8}\right)(1-y)
+\frac{c^{-2}+\rho+(13+7c+5c^2)/6+\varepsilon}{8}+\frac{27}{10}y\right].
\end{equation}
Since $y\le1/3$ and $c<5/9$, the $y$-dependent part inside the brackets is
\[
y\left(\frac{27}{10}-\frac7{4c}+\frac{3y}{4c}\right)
\le y\left(\frac{27}{10}-\frac3{2c}\right)\le0.
\]
Using $\varepsilon\le1/2$, reducing by $c^3+c^2+c=1$ and substituting the upper bound $c<68/125$ gives
\[
\eqref{eq:finalbound}\le\frac{34+8c+31c^2}{48}<\frac{371297}{375000}<1.
\]
Thus \eqref{eq:scalar} holds and the normalized comparison follows. Multiply the normalized inequality by $L$ to obtain \eqref{eq:strong}. Choosing a minimizer on $P\cap\ball(0,\norm\vecd)$ gives the asserted decrease at the attained radius.
\qed\end{proof}

\begin{corollary}[A uniform gap after the first full step]\label{cor:later}
Under the assumptions of Theorem~\ref{thm:main}, equality in \eqref{eq:ratio} with $D^\star(r_k)>0$ is possible only at $k=1$. In fact, for every $k\ge2$,
\begin{equation}\label{eq:later}
 D_k\ge\frac{\rho+\delta}{1+\delta}\,D^\star(r_k),\qquad
 \delta=\frac{(1-c)^2}{44}.
\end{equation}
\end{corollary}

\begin{proof}
Translate the starting point to the origin and set $N=k$.
Work first with the normalized objective $f/L$ as in Lemma~\ref{lem:chain}. For full steps $T=N$. When $N\ge3$, the parameters $\varepsilon$ and $y$ in \eqref{eq:finalbound} both equal $1/N$. On setting $\varepsilon=y$, the bound becomes a convex quadratic $M(y)$ on $[0,1/3]$, with $M''(y)=3(1-c)^2/(4c^3)>0$. Its endpoint values reduce to
\[
 M(0)=\frac{65c^2+16c+65}{96},\qquad
 M(1/3)=\frac{431+80c-21c^2}{480}.
\]
Both are less than $\vartheta=44/45$ by \eqref{eq:rootbounds}. For $N=2$, Appendix~\ref{app:two} gives $1-\mathcal E(1)=\mathcal Q(1)/\mathcal D(1)>1/40$ since $\mathcal Q(1)>5/2$ and $\mathcal D(1)<100$. Thus $\mathcal E(1)<39/40<\vartheta$ as well. In the notation of Lemma~\ref{lem:scalar}, weighted Cauchy--Schwarz therefore gives $\beta\norm{\sum_i\vect_i}^2\le\vartheta E$. The right-hand side of \eqref{eq:chain} is at least $(\vartheta^{-1}-1)\beta\norm{\sum_i\vect_i}^2$.

The sum telescopes. With $\ell_0=T/c$, $\ell_N=\rho T$ and $c\rho=1-c$, its contribution is
\[
 \sum_i\vect_i=\frac{\vecd-c\vecu}{\rho T},\qquad
 \beta\left\lVert\sum_i\vect_i\right\rVert^2=\frac{\norm{\vecd-c\vecu}^2}{2T}.
\]
Return to the original objective. Let $H=k/L$, $r=\norm\vecd$, $D=D_k$ and $W=D^\star(r)$, and choose a minimizer $\vecu$ on the comparison ball. Then $\norm{\vecd-c\vecu}\ge(1-c)r$. Dropping the nonnegative signed term in \eqref{eq:chain} yields $D-\rho W\ge\delta r^2/(2H)$. By \eqref{eq:baselinegap}, $W-D\le r^2/(2H)$. Combining these inequalities gives \eqref{eq:later}, since $\vartheta^{-1}-1=1/44$. The improvement over $\rho$ is $\delta(1-\rho)/(1+\delta)>0$. The example in Section~\ref{sec:sharp} attains $\rho$ at $k=1$.\qed
\end{proof}
The distinction between full and shortened steps is material here. In the equality example, a second update with stepsize $\tau$ gives $(1,(1+\tau)b)$, which tends to the first iterate as $\tau\downarrow0$. The restricted optimal value is continuous in the radius by the compact-ball argument of Section~\ref{sec:flow}. Thus a uniformly larger factor cannot cover every two-step trajectory with an arbitrarily short final update.

\section{From attained radii to prescribed trust regions}\label{sec:applications}
For a given radius $\Delta$, an outer algorithm may require a point whose decrease is a fixed fraction of $D^\star(\Delta)$. We first interpret the information supplied by each iterate and then derive a stopping rule. As before $\vecx_0=0$.

\subsection{Value and distance bounds at the attained radius}
Write $f_r^\star=f(0)-D^\star(r)$ and use $\vecd,r,D,H$ from Proposition~\ref{thm:strong}. Set $\gamma=\lambda/H$.

\begin{corollary}[Value and distance certificates]\label{cor:cert}
The restricted optimal value and every feasible competitor $\vecu$ satisfy
\begin{align}
 f(0)-D/\rho &\le f_r^\star\le f(\vecd),\label{eq:attainedvalue}\\
 \norm{\vecu}^2 &\ge r^2+\frac{\rho[f(0)-f(\vecu)]-D}{\gamma}.
 \label{eq:exclusion}
\end{align}
In particular, $0\le f(\vecd)-f_r^\star\le(\rho^{-1}-1)D$. Every feasible point that improves on $f(0)$ by more than $D/\rho$ lies strictly outside the attained ball.
\end{corollary}
\begin{proof}
Take $R=r$ in \eqref{eq:affine} and use feasibility of $\vecd$ for \eqref{eq:attainedvalue}. Rearranging \eqref{eq:strong} gives \eqref{eq:exclusion}.\qed\end{proof}

There is also a regularization interpretation of \eqref{eq:strong}. Define $F_H(\vecu)=f(\vecu)+c\norm{\vecu}^2/(2H)$. Dividing \eqref{eq:strong} by $\rho$ and using $\lambda/\rho=c/2$ gives the equivalent bound
\[
  F_H(\vecd)-\min_{\vecu\in P}F_H(\vecu)\le(\rho^{-1}-1)D .
\]
The minimum exists by strong convexity and coercivity. In the equality example of Section~\ref{sec:sharp}, $H=1$ and the multiplier in \eqref{eq:sharpKKT} is $c$, so $\vecu^\star$ minimizes $F_H$ and the bound is exact. 
For unconstrained gradient descent from the origin with a constant stepsize $0<h\le 1/L$, Wu et al.~\cite[Theorem~5.1]{Wu2025} bound the distance to the minimizer of $f(\vecu)+\norm{\vecu}^2/(2H)$. Our bound controls the objective gap for $F_H$, whose quadratic term has coefficient $c/(2H)$.

\subsection{Certified stopping at a prescribed radius}\label{sec:stopping}
Fix $\Delta>0$ and use the nominal stepsize $1/L$. At a current point $\vecx\in P$ strictly inside the ball, consider the projected path
\begin{equation}\label{eq:boundary}
 \vecv(t)=\Pi_P\bigl(\vecx-(t/L)\nabla f(\vecx)\bigr),\qquad
 0\le t\le1,\qquad \vecy=\vecv(1).
\end{equation}
If the full trial $\vecy$ reaches or crosses the sphere, return any $\vecd=\vecv(\tau)$ with $\norm{\vecd}=\Delta$. The fraction $\tau$ shortens the step inside the projection. Intersecting the straight segment from $\vecx$ to $\vecy$ with the sphere can produce a different point.

\begin{corollary}[Boundary return]\label{cor:hit}
Suppose that, after finitely many full steps strictly inside the ball, a full trial satisfies $\norm{\vecy}\ge\Delta$. A boundary parameter $\tau\in(0,1]$ then exists, and every such return satisfies $f(0)-f(\vecd)\ge\rho D^\star(\Delta)$.
\end{corollary}
\begin{proof}
Nonexpansiveness of $\Pi_P$ makes $\vecv$ continuous, with $\vecv(0)=\vecx$. Since $\norm{\vecx}<\Delta\le\norm{\vecv(1)}$, the intermediate value theorem supplies $\tau$. Proposition~\ref{thm:strong} applies to the preceding full steps and this final update. For any competitor in the ball its signed squared-distance term is nonnegative. The equality instance in Section~\ref{sec:sharp} returns on its first trial, so the boundary guarantee is sharp.
\qed\end{proof}

Full iterates may approach the sphere without reaching it. For example, take $f(x)=(x-1)^2/2$ on $\R$, $\Delta=1$ and $L=2$. This valid upper bound gives $x_j=1-2^{-j}$ for every $j\ge0$. At an interior trial we can bound the remaining improvement in two ways. The estimate \eqref{eq:affine} uses the displacement from the start, whereas a residual bound uses the last projected step.

After $N-1$ full steps, take $\vecx=\vecx_{N-1}$ in \eqref{eq:boundary}. For $0<t\le1$ let $h=t/L$, $H(t)=(N-1+t)/L$, $r(t)=\norm{\vecv(t)}$, and define
\begin{equation}\label{eq:interiorcertificate}
 D(t)=f(0)-f(\vecv(t)),\qquad
 E(t)=\frac{\Delta+r(t)}{h}\norm{\vecv(t)-\vecx}.
\end{equation}
We allow only the last step to be shortened.

\begin{proposition}[A certificate and a stopping rule at a prescribed radius]\label{prop:termination}
For every $t\in(0,1]$ with $r(t)\le\Delta$,
\begin{equation}\label{eq:joint}
 D(t)\le D^\star(\Delta)\le U(t):=
 \min\left\{\frac{D(t)}{\rho}+\frac{c\bigl(\Delta^2-r(t)^2\bigr)}{2H(t)},\,D(t)+E(t)\right\}.
\end{equation}
Start at zero. At each full trial, return a boundary point as in Corollary~\ref{cor:hit} if $r(1)\ge\Delta$. Otherwise return $\vecy$ if
\begin{equation}\label{eq:interiorstop}
 E(1)\le\theta D(1),\qquad \theta=(1-\rho)/\rho .
\end{equation}
If neither test holds, accept $\vecy$ as the next iterate and repeat. In exact arithmetic, assuming exact location of a boundary parameter when required, the rule terminates after finitely many full trials. Its output $\vecd\in P\cap\ball(0,\Delta)$ satisfies $f(0)-f(\vecd)\ge\rho D^\star(\Delta)$, with sharp uniform factor $\rho$. If the rule continues beyond its first trial, then $D_1=f(0)-f(\vecx_1)>0$ and the total number of full trials, including the terminal trial, is at most
\begin{equation}\label{eq:trialcount}
 1+\left\lceil\frac{8L\Delta^2}{\theta^2D_1}\right\rceil .
\end{equation}
\end{proposition}
\begin{proof}
Feasibility gives the lower bound in \eqref{eq:joint}. The first upper bound follows from \eqref{eq:affine} with $R=\Delta$. For the second, abbreviate $\vecv(t)$ to $\vecv$, $\vecs=\vecv-\vecx$ and $\vecb=\nabla f(\vecv)-\nabla f(\vecx)$. Projection optimality gives $\vecn=-\vecs/h-\nabla f(\vecx)\in N_P(\vecv)$. Adding the two ordered interpolation inequalities for $f/L$ in \eqref{eq:interpolation} yields $\ip{\vecb}{\vecs}\ge\norm{\vecb}^2/L$. Hence $\vecw=\nabla f(\vecv)+\vecn=\vecb-\vecs/h$ satisfies
\[
 \norm{\vecw}^2
 \le\frac{\norm{\vecs}^2}{h^2}
       -\left(\frac{2}{Lh}-1\right)\norm{\vecb}^2
 \le\frac{\norm{\vecs}^2}{h^2}.
\]
For $\vecu\in P\cap\ball(0,\Delta)$, convexity and normality imply
\[
 f(\vecv)-f(\vecu)\le\ip{\nabla f(\vecv)}{\vecv-\vecu}
 \le\ip{\vecw}{\vecv-\vecu}
 \le(\Delta+r(t))\norm{\vecw}\le E(t).
\]
This proves \eqref{eq:joint}. At a boundary return its first upper bound is $D(t)/\rho$. At an interior return its second upper bound is at most $D(1)/\rho$ by \eqref{eq:interiorstop}. Sharpness follows from the first-step equality example in Section~\ref{sec:sharp}.

Let $\vecy_j$ denote the $j$th full trial and put $D_0=0$, $D_j=f(0)-f(\vecy_j)$ and $E_j=L(\Delta+\norm{\vecy_j})\norm{\vecy_j-\vecx_{j-1}}$. On continuation $\vecx_j=\vecy_j$. If the first trial equals the origin, \eqref{eq:interiorstop} holds with both sides zero. Otherwise \eqref{eq:descent} gives $D_1>0$. Each trial $j$ accepted for continuation has $E_j>\theta D_j$ and $\norm{\vecx_j}<\Delta$, whence
\[
 D_j-D_{j-1}\ge\tfrac L2\norm{\vecx_j-\vecx_{j-1}}^2
 >\frac{\theta^2D_j^2}{8L\Delta^2}.
\]
For $j\ge2$ division by $D_{j-1}D_j$ gives $D_{j-1}^{-1}-D_j^{-1}>\theta^2/(8L\Delta^2)$. Thus any $m$ further accepted trials after the first satisfy $m<8L\Delta^2/(\theta^2 D_1)$. There can be only finitely many such trials. Counting the first and terminal trials gives \eqref{eq:trialcount}. The count treats a boundary search as part of the terminal trial. Locating its parameter can require additional projections.
\qed\end{proof}

\paragraph{Finite budgets and approximate boundary location.}
If the budget expires at a feasible trial $t>0$, \eqref{eq:joint} gives
\[
 f(0)-U(t)\le f_\Delta^\star\le f(\vecv(t)).
\]
It requires no further gradient evaluation or projection once $\vecv(t)$ and its value are known. If $U(t)>0$, the certified fraction is at least $D(t)/U(t)$. If $U(t)=0$, the trial is optimal. For any $\epsilon\ge0$ the single test
\begin{equation}\label{eq:inexactboundary}
 \rho U(t)\le(1+\epsilon)D(t)
 \quad\Longrightarrow\quad
 D(t)\ge\frac{\rho}{1+\epsilon}D^\star(\Delta)
\end{equation}
covers both types of return. For $\epsilon=0$ and $r(1)<\Delta$, the first term in the minimum strictly exceeds $D(1)/\rho$. Thus the test at $t=1$ is exactly \eqref{eq:interiorstop}.

For $\epsilon>0$ there is also a purely geometric sufficient condition,
\[
 r(t)\ge\Delta\sqrt{\frac{2\lambda}{2\lambda+\epsilon}}.
\]
Indeed, $r(t)^2\le2H(t)D(t)$ by the proof of Proposition~\ref{prop:baseline}. Hence $\lambda(\Delta^2-r(t)^2)\le\epsilon r(t)^2/2\le\epsilon H(t)D(t)$, so the first upper bound in \eqref{eq:joint} suffices. At a crossing, bisect a bracket $[a,b]$ with $r(a)<\Delta\le r(b)$, taking $r(0)=\norm{\vecx}$. After $m$ bisections, nonexpansiveness gives $\Delta-r(a)\le 2^{-m}\norm{\nabla f(\vecx)}/L$. Thus a positive inner endpoint satisfies the condition after finitely many bisections, unless a boundary point is found earlier. This argument requires no monotonicity of $r(t)$.

\paragraph{An interior return.} For $x_j=1-2^{-j}$ above, $E_j/D_j=2/(2^j-1)+6/(2^j+1)$ decreases strictly. At trials five and six the ratios are $84/341$ and $508/4095$, respectively. Since $4/21<\theta<1/5$ by \eqref{eq:rootbounds}, the rule first stops at $x_6=63/64$.

\subsection{Convex quadratic models and the boundary Cauchy point}\label{sec:TCG}
At a feasible center of a trust-region method, let $\vecd$ denote displacement from the center and let the closed convex set $P$ describe the translated constraints. Consider
\begin{equation}\label{eq:TR}
 q^\star=\min_{\vecd\in P,\ \norm{\vecd}\le\Delta} q(\vecd),\qquad
 q(\vecd)=\vecg^{\mathsf T}\vecd+\tfrac12\vecd^{\mathsf T}\matrixB\vecd,
 \qquad 0\preceq\matrixB\preceq L\matrixI,
\end{equation}
where $0\in P$, $\Delta>0$ and $L>0$. Classical trust-region methods choose a model step on a prescribed ball \cite{Conn2000,More1983}. Burke, Mor\'e and Toraldo \cite[Eqs.~(3.4) and (3.8)]{Burke1990} measure sufficient model reduction relative to a projected gradient trial. Our reference value is the optimal reduction over the entire feasible trust region. Beck and Vaisbourd \cite{BeckVaisbourd2018} analyze first-order methods applied directly to a quadratic model on a prescribed ball. Here the full trial in \eqref{eq:boundary} projects $\vecd-(\vecg+\matrixB\vecd)/L$ onto $P$. The ball determines when the model step can be returned.
\begin{corollary}[Feasible model decrease]\label{cor:TR}
The rule of Proposition~\ref{prop:termination}, applied to \eqref{eq:TR} under the same exact-arithmetic assumptions, returns a feasible $\vecd$ satisfying $-q(\vecd)\ge\rho(-q^\star)$. The same guarantee applies to the boundary-only rule whenever it returns on the sphere.
\end{corollary}
\begin{proof}
The model has $L$-Lipschitz gradient and $q(0)=0$. Apply Proposition~\ref{prop:termination} and Corollary~\ref{cor:hit}, respectively. The quadratic in Section~\ref{sec:sharp} belongs to this class and attains equality.
\qed\end{proof}

For the remainder of this section take $P=\R^n$. For $\vecg\ne0$ the Cauchy point minimizes $q$ on the feasible ray in direction $-\vecg$ \cite[Sect.~6.3.2]{Conn2000}. Unpreconditioned truncated conjugate gradient (CG), initialized at zero, starts on this same ray \cite{Steihaug1983}. If the nominal gradient trial reaches the sphere or passes it, truncation amounts to one full step with a possibly larger Lipschitz bound.
\begin{corollary}[Boundary Cauchy point]\label{cor:guard}
For $P=\R^n$ and $0<\Delta\le\norm{\vecg}/L$, the boundary Cauchy point $\vecd_{\rm C}=-\Delta\vecg/\norm{\vecg}$ satisfies $-q(\vecd_{\rm C})\ge\rho(-q^\star)$. The factor is sharp. In exact arithmetic, unpreconditioned truncated CG starting at zero returns $\vecd_{\rm C}$ at its first step, provided no residual test stops the method before this step.
\end{corollary}
\begin{proof}
Set $\widehat L=\norm{\vecg}/\Delta\ge L$. The gradient of $q$ is $\widehat L$-Lipschitz, so Theorem~\ref{thm:main} applies with this upper bound. Its first full step $-\vecg/\widehat L$ is $\vecd_{\rm C}$ and its attained radius is $\Delta$. The quadratic equality instance takes $L=1$ and $\Delta=\norm{\vecg}$.

Along $\vecd=-t\vecg$, the feasible interval is $0\le t\le\Delta/\norm{\vecg}$. If $\vecg^{\mathsf T}\matrixB\vecg>0$, the unconstrained ray minimizer occurs at $t_{\rm CG}=\norm{\vecg}^2/(\vecg^{\mathsf T}\matrixB\vecg)\ge1/L\ge\Delta/\norm{\vecg}$. If $\vecg^{\mathsf T}\matrixB\vecg=0$, the model decreases linearly along the ray. Both cases give the indicated Cauchy point and the first truncated-CG return.
\qed\end{proof}

For small radii the elementary estimate $-q(\vecd_{\rm C})\ge\Delta\norm{\vecg}-L\Delta^2/2$, together with $-q^\star\le\Delta\norm{\vecg}$, gives
\[
 -q(\vecd_{\rm C})\ge
 \max\left\{\rho,\,1-\frac{L\Delta}{2\norm{\vecg}}\right\}(-q^\star),
 \qquad 0<\Delta\le\norm{\vecg}/L.
\]
The second term tends to one as $\Delta$ tends to zero for a fixed model. The first is the best constant valid uniformly over the indicated range. When $L$ is available, the condition can be checked before computing $\matrixB\vecg$.

\paragraph{Other first-step boundary returns.}
In exact arithmetic, if $\vecg\ne0$ and the initial residual test has not stopped truncated CG, its first step reaches the boundary exactly when
$\Delta\,\vecg^{\mathsf T}\matrixB\vecg\le\norm{\vecg}^3$, including zero curvature. This condition compares the sphere with the ray minimizer, so it can hold even when the nominal gradient trial lies strictly inside the ball. On this larger class substitution gives
\[
 -q(\vecd_{\rm C})\ge\tfrac12\Delta\norm{\vecg}\ge\tfrac12(-q^\star).
\]
Equality throughout would imply $-q^\star=\Delta\norm{\vecg}$. Since $\matrixB\succeq0$, a model minimizer would then have to maximize the linear decrease on the ball. That maximizer is uniquely $\vecd_{\rm C}$, contradicting a fraction of $1/2$. Thus the fraction is strictly greater than $1/2$, and the following example shows that its infimum is $1/2$. Yuan's theorem \cite[Theorem~2]{Yuan2000} gives a half-decrease bound for the complete truncated-CG return on positive definite models, including returns after several iterations.
\par For a positive definite example with strict crossing, take $\Delta=1$ and, for $0<\varepsilon<1/2$, set
\[
 \vecg=-(\sqrt\varepsilon,\sqrt{1-\varepsilon}),\qquad
 \matrixB=\operatorname{diag}\bigl((1-\varepsilon)/\varepsilon,\varepsilon\bigr).
\]
Here $\norm{\vecg}=1$ and $\vecg^{\mathsf T}\matrixB\vecg=1-\varepsilon^2<1$, so the first ray minimizer lies beyond the sphere and $-q(\vecd_{\rm C})=(1+\varepsilon^2)/2$. The feasible point $(0,1)$ gives $\sqrt{1-\varepsilon}-\varepsilon/2\le-q^\star\le1$, with the upper bound following from positive semidefiniteness. Hence the ratio tends to $1/2$ as $\varepsilon\downarrow0$. The least Lipschitz bound is $(1-\varepsilon)/\varepsilon>1$, so these examples lie outside the range of Corollary~\ref{cor:guard}.

\section{Accelerated gradient and Frank--Wolfe methods}\label{sec:comparison}
The two methods raise different questions. 
For accelerated gradient, how does the guarantee change when we measure the radius at the main iterate or at the auxiliary point? For Frank--Wolfe, can a suitable choice of stepsize compensate for the direction selected by the linear minimization oracle?

\subsection{Two comparison radii for accelerated gradient}\label{sec:accel}
Throughout this subsection take $P=\R^n$ in the definition of $D^\star$. Let $f:\R^n\to\R$ be convex and globally $L$-smooth, with $L>0$. Consider an unconstrained estimate-sequence construction with $A_0=0$ and $\vecx_0=\vecz_0=0$. Choose $a_k>0$ with $La_k^2\le A_k+a_k$, and set
\begin{equation}\label{eq:accel}
\begin{aligned}
A_{k+1}&=A_k+a_k, \qquad
\vecy_k=\frac{A_k\vecx_k+a_k\vecz_k}{A_{k+1}},\\
\vecg_k&=\nabla f(\vecy_k),\qquad \vecz_{k+1}=\vecz_k-a_k\vecg_k,\\
\vecx_{k+1}&=\vecy_k-\frac{a_k^2}{A_{k+1}}\vecg_k
=\frac{A_k\vecx_k+a_k\vecz_{k+1}}{A_{k+1}}.
\end{aligned}
\end{equation}
This is a three-sequence form of accelerated gradient \cite{Nesterov1983}. At the nominal weight $\widehat a_k=(1+\sqrt{1+4LA_k})/(2L)$ the gradient multiplier in the main update is $1/L$, as in the Euclidean unconstrained case of the method of similar triangles \cite{GasnikovNesterov2018}. We allow all $0<a_k\le\widehat a_k$.

Write $D_N=f(0)-f(\vecx_N)$. Theorem~\ref{thm:accel} and Corollary~\ref{cor:accel-own} give, respectively,
\[
 \begin{aligned}
 \text{auxiliary radius}\qquad &D_N\ge\tfrac12 D^\star(\norm{\vecz_N}),\\
 \text{main iterate's radius}\qquad &D_N\ge\tfrac35 D^\star(\norm{\vecx_N}).
 \end{aligned}
\]
The first factor is asymptotically sharp. The inequality holds even if $\vecx_N$ lies outside the auxiliary ball.

\begin{theorem}[Sharp auxiliary-radius comparison]\label{thm:accel}
For every $N\ge1$, the iterates of \eqref{eq:accel} satisfy
\begin{equation}\label{eq:accelratio}
 D_N\ge\tfrac12 D^\star(\norm{\vecz_N}).
\end{equation}

If $\norm{\vecz_j}\le\norm{\vecz_N}$ for $1\le j\le N$, then $\norm{\vecx_N}\le\norm{\vecz_N}$, so \eqref{eq:accelratio} bounds the decrease at a feasible point of the auxiliary ball. The factor $1/2$ is asymptotically sharp, even for two-dimensional convex quadratics with actual smoothness constant $L$ and nominal weights at every step.
\end{theorem}
\begin{proof}
We use the same potential for both radii. For $\vecv\in\R^n$, set
\[
 \mathcal P_k(\vecv)=A_k[f(\vecx_k)-f(\vecv)]+\tfrac12\norm{\vecz_k-\vecv}^2,\qquad
 d_k(\vecv)=f(\vecv)-f(\vecy_k)-\ip{\vecg_k}{\vecv-\vecy_k}.
\]
Convexity gives $d_k(\vecv)\ge0$. Put $h_k=a_k^2/A_{k+1}\le1/L$. Smoothness gives
\[
 f(\vecy_k)-f(\vecx_{k+1})\ge h_k(1-Lh_k/2)\norm{\vecg_k}^2
 \ge \tfrac12 h_k\norm{\vecg_k}^2.
\]
Expand the squared distances in $\mathcal P_k(\vecv)-\mathcal P_{k+1}(\vecv)$ and use $A_k(\vecx_k-\vecy_k)+a_k(\vecz_k-\vecy_k)=0$. Since $A_{k+1}h_k=a_k^2$, we obtain
\begin{align*}
 \mathcal P_k(\vecv)-\mathcal P_{k+1}(\vecv)
 &= A_kd_k(\vecx_k)+a_kd_k(\vecv)\\
 &\quad +A_{k+1}[f(\vecy_k)-f(\vecx_{k+1})]-\tfrac12 a_k^2\norm{\vecg_k}^2\\
 &\ge A_kd_k(\vecx_k)+a_kd_k(\vecv).
\end{align*}
For fixed $\vecv$, summation gives $\mathcal P_N(\vecv)\le\mathcal P_0(\vecv)=\norm{\vecv}^2/2$. Taking first $\vecv=0$ and then any $\vecv$ with $\norm{\vecv}\le r:=\norm{\vecz_N}$ gives
\[
 2A_N[f(0)-f(\vecx_N)]\ge r^2,\qquad
 2A_N[f(\vecx_N)-f(\vecv)]\le\norm{\vecv}^2-\norm{\vecv-\vecz_N}^2\le r^2.
\]
Thus $f(\vecx_N)-f(\vecv)\le f(0)-f(\vecx_N)$ throughout this ball, which proves \eqref{eq:accelratio}. Moreover, the last identity in \eqref{eq:accel} gives
\[
 A_{k+1}\vecx_{k+1}=A_k\vecx_k+a_k\vecz_{k+1},\qquad
 \vecx_N=\sum_{k<N}\frac{a_k}{A_N}\vecz_{k+1}.
\]
This convex combination belongs to $\ball(0,r)$ if all its terms do.

For sharpness, fix $L,\Delta>0$ and generate $N$ nominal weights. Set $b=\Delta/A_N$ and
\[
f(u_1,u_2)=-bu_1+\tfrac L2u_2^2.
\]
Let $\vece_1=(1,0)$ be the first coordinate vector. All queries lie on the first axis, so $\vecz_j=bA_j\vece_1$ and $\vecz_N=\Delta \vece_1$ is the first auxiliary boundary hit. The identity
\[
2a_kA_{k+1}=A_{k+1}^2-A_k^2+a_k^2
\]
shows, after summation, that
\[
\vecx_N=\frac b{2A_N}\left(A_N^2+\sum_{k<N}a_k^2\right)\vece_1.
\]
The ball minimizer is $\vecu^\star=\Delta \vece_1$, and the decrease ratio is
\[
\frac{f(0)-f(\vecx_N)}{f(0)-f(\vecu^\star)}
=\frac12\left(1+\frac{\sum_{k<N}a_k^2}{A_N^2}\right).
\]
The nominal weights increase and $La_{N-1}^2=A_N$. If $t_j=\sqrt{LA_j}$, then $t_1=1$ and $t_{j+1}=(1+\sqrt{1+4t_j^2})/2\ge t_j+1/2$. Hence
\[
0<\frac{\sum_{k<N}a_k^2}{A_N^2}\le\frac{a_{N-1}}{A_N}
=\frac1{t_N}\le\frac2{N+1}\longrightarrow0.
\]
Here $b$ varies with $N$ to keep the auxiliary radius fixed.
\qed\end{proof}

On any ball of radius $R$ about zero, the minimizer in this example is $R\vece_1$. Thus $D_N=D^\star(\norm{\vecx_N})$ even as $D_N/D^\star(\norm{\vecz_N})\to1/2$. In general, even the ordering of the radii can change. For $f(x)=(x-1)^2/2$ and $L=1$, the admissible weights $(3/4,3/2,3/2,5/2)$ give $(x_2,z_2)=(1,9/8)$ and $(x_4,z_4)=(1,97/100)$. We therefore estimate the displacement of the main iterate directly.

\begin{corollary}[Decrease at the radius of the main iterate]\label{cor:accel-own}
Under the assumptions of Theorem~\ref{thm:accel}, for every $N\ge1$,
\begin{equation}\label{eq:own-improved}
 f(0)-f(\vecx_N)\ge \frac35 D^\star(\norm{\vecx_N}).
\end{equation}
For every $\epsilon>0$, the factor $3/5$ can be replaced by $3/4-\epsilon$ whenever $LA_N$ exceeds a threshold depending only on $\epsilon$.
\end{corollary}
\begin{proof}
Use $\mathcal P_k$, $d_k$ and $h_k$ from the proof of Theorem~\ref{thm:accel}. Write $\vecx=\vecx_N$, $\vecz=\vecz_N$, $A=A_N$, $\sigma=LA$, $r=\norm{\vecx}$ and $D=f(0)-f(\vecx)$. Put
\[
 \vecs_k=\vecx_{k+1}-\vecx_k,\quad \vecdelta_k=\vecz_k-\vecx_k,\quad
 b_k=1+\frac{A_k}{A_{k+1}},\quad R=R_N=\frac1A\sum_{k<N}\frac{a_k}{b_k}.
\]
Then $1/2<R\le1$ since $1\le b_k<2$.

\emph{Displacement estimate.}
Take $\vecv=\vecx_k$ in the one-step inequality for $\mathcal P_k$ before summing. Since $\vecz_{k+1}-\vecx_k=(A_{k+1}/a_k)\vecs_k$, division by $A_{k+1}$ gives
\[
 f(\vecx_k)+\frac{\norm{\vecdelta_k}^2}{2A_{k+1}}
 \ge f(\vecx_{k+1})+\frac{\norm{\vecs_k}^2}{2h_k}+d_k(\vecx_k).
\]
Set $K_0=0$, $K_k=\norm{\vecdelta_k}^2/(2A_k)$ for $k\ge1$, and
\[
 V_k=f(\vecx_k)+K_k,\qquad J_k=\frac{2a_kK_k}{A_{k+1}},\qquad J=\sum_{k<N}J_k.
\]
We have $K_k-\norm{\vecdelta_k}^2/(2A_{k+1})=J_k/2$. Also, $\vecdelta_{k+1}=(A_k/a_k)\vecs_k$ gives
\[
 \frac{\norm{\vecs_k}^2}{2h_k}-K_{k+1}
 =\frac{A_{k+1}^2-A_k^2}{2a_k^2 A_{k+1}}\norm{\vecs_k}^2
 =\frac{b_k}{2a_k}\norm{\vecs_k}^2 .
\]
Both identities hold at $k=0$ since $\vecdelta_0=\vecdelta_1=0$. Consequently
\[
 V_k-V_{k+1}\ge\frac{b_k}{2a_k}\norm{\vecs_k}^2+\frac{J_k}{2}+d_k(\vecx_k).
\]
Sum over $k<N$ and use $r^2\le AR\sum_{k<N} b_k\norm{\vecs_k}^2/a_k$ by Cauchy--Schwarz. Together with $\mathcal P_N(\vecv)\le\norm{\vecv}^2/2$ this gives
\begin{align}
 2AD&\ge r^2/R+\norm{\vecx-\vecz}^2+AJ,\label{eq:own-energy}\\
 2A[f(\vecx)-f(\vecv)]&\le\norm{\vecv}^2-\norm{\vecv-\vecz}^2
 \qquad(\vecv\in\R^n).\label{eq:own-est}
\end{align}

\emph{A bound at the main iterate's radius.}
For $N=1$ we have a gradient step with stepsize $a_0\le 1/L$. Theorem~\ref{thm:main} with Lipschitz bound $1/a_0$ gives the stronger factor $\rho_\star$. Suppose $N\ge2$. The key is to retain the terms $a_kd_k(\vecv)$ in the estimate for $\mathcal P_N$. Write
\[
 P_k=A_k/A,\qquad
 \mu=\frac1A\sum_{k<N}a_kP_k
 =\tfrac12\Bigl(1-\sum_{k<N}a_k^2/A^2\Bigr),\qquad q=\frac{\mu}{1-\mu}.
\]
Thus $0<q<1$. Put $\vecdelta=\vecz-\vecx$. By the averaging identity in Theorem~\ref{thm:accel}, $\vecx=-\sum_{k<N}a_k(1-P_k)\vecg_k$. For every $\vecv$,
\[
 \vecx-(1-\mu)\vecz
 =\sum_{k<N}a_k(P_k-\mu)(\vecg_k-\nabla f(\vecv)).
\]
Since $\sum_{k<N}a_k(P_k-\mu)^2\le A\mu(1-\mu)$, smooth convex interpolation \eqref{eq:interpolation} applied to $f/L$ and Cauchy--Schwarz give
\[
 W(\vecv):=2\sum_{k<N}a_k d_k(\vecv)
 \ge \frac1L\sum_{k<N}a_k\norm{\vecg_k-\nabla f(\vecv)}^2
 \ge\frac{\norm{\vecdelta-q\vecx}^2}{\sigma q}.
\]
Summing the full one-step inequality for $\mathcal P_k$ therefore allows us to subtract $W(\vecv)$ on the right of \eqref{eq:own-est}.

For arbitrary $\vecu$ put $G=f(\vecx)-f(\vecu)$, $\vecs=\vecu-\vecx$, $\ell=\norm{\vecs}^2$ and $e=\norm{\vecu}^2-r^2$. For $t>1$ take $\vecv=\vecx+t\vecs$. Convexity of $L\norm{\cdot}^2/2-f$ gives $tG\le f(\vecx)-f(\vecv)+Lt(t-1)\ell/2$. Using the strengthened \eqref{eq:own-est}, $\norm{\vecv}^2=r^2+te+t(t-1)\ell$ and \eqref{eq:own-energy}, we obtain
\begin{align*}
 2AtG&\le 2ARD+te+(1+\sigma)t(t-1)\ell\\
 &\quad-R\norm{\vecdelta}^2-\norm{t\vecs-\vecdelta}^2-W(\vecv).
\end{align*}
Set $B=1+R+1/(\sigma q)$. Completing the square in $\vecdelta$ gives
\[
 R\norm{\vecdelta}^2+\norm{t\vecs-\vecdelta}^2+W(\vecv)
 \ge t^2\ell+\frac{q r^2}{\sigma}-\frac{\norm{t\vecs+\vecx/\sigma}^2}{B}.
\]
Since $2\ip{\vecx}{\vecs}=e-\ell$, the coefficient of $\ell$ in the upper bound is $(1+\sigma)t(t-1)-t^2+(t^2-t/\sigma)/B$. Set
\[
 t=\frac{(1+\sigma)B+1/\sigma}{\sigma B+1}>1,\qquad
 \kappa=\frac{q-1/(\sigma B)}{\sigma}>0,\qquad T=t+\kappa .
\]
This choice cancels the coefficient of $\ell$ and leaves
$2AtG\le 2ARD+t(1+1/(\sigma B))e-\kappa r^2$.
Since $2AG\le r^2+e$ by \eqref{eq:own-est}, we conclude that
\begin{equation}\label{eq:accel-signed}
 G\le\psi D+
 \left(1+\frac{t}{T\sigma B}\right)\frac{e}{2A},
 \qquad \psi=\frac{R}{T}.
\end{equation}
In particular $D^\star(r)\le(1+\psi)D$.

\emph{A uniform bound on $\psi$.}
Put $w=\sqrt{\sigma}$ and $v=\sigma q(1+R)$. Direct substitution gives
\begin{align*}
 \sigma(T-1)
 &=1+\frac{qv}{1+v}-\frac{\sigma q}{1+v+q}
 \ge 1+\frac{v^2-\sigma v}{\sigma(1+R)(1+v)}\\
 &\ge 1-\frac{\sigma}{(1+R)(1+\sqrt{1+\sigma})^2}
 \ge 1-\frac{2w}{15}.
\end{align*}
The second inequality follows by expanding $(v+1-\sqrt{1+\sigma})^2\ge0$. The last uses $R\ge1/2$ and the fact that $w/(1+\sqrt{1+w^2})^2$ attains its maximum $1/(3\sqrt3)<1/5$ at $w=\sqrt3$.

To bound $R$, put $w_j=\sqrt{LA_j}$ and $S_j=L\sum_{k<j}a_k^2/(A_k+A_{k+1})$. Then $S_N=\sigma(2R-1)$ and $S_j\le w_j^2$. With $b=\sqrt{A_k/A_{k+1}}$, the inequality $La_k^2\le A_{k+1}$ gives
\[
 S_{k+1}-S_k\le\frac{1+b}{1+b^2}(w_{k+1}-w_k)
 \le\tfrac{11}{9}(w_{k+1}-w_k).
\]
If $w\ge1/6$, take the first $j$ with $w_j\ge1/6$. For $w_j\le1$, checking the endpoints of $[1/6,1]$ gives $S_j\le w_j^2\le 11w_j/9-1/6$ by convexity. For $w_j>1$ the last summand is at most $La_{j-1}^2/A_j\le1$, so $S_j\le1/36+1\le 11w_j/9-1/6$ as well. Summing from $j$ gives $S_N\le 11w/9-1/6$. Consequently
\[
 \sigma(2T-3R)\ge 2-\tfrac4{15}w+\tfrac12 w^2-\tfrac32 S_N
 \ge \tfrac12(w-21/10)^2+\tfrac9{200}>0 .
\]
For $w<1/6$ the first lower bound is positive by $S_N\le w^2$. Thus $\psi\le2/3$, proving \eqref{eq:own-improved}.

\emph{Asymptotic bound.}
To improve the factor for large $\sigma$ we retain $J$ in \eqref{eq:own-energy}. Put $m=\max_{k<N}a_k$ and $H=\sum_{k<N}h_k$. Since $La_k^2\le A_{k+1}$, we have $m\le\sqrt{A/L}$ and
\[
 H\le\frac1{\sqrt L}\sum_{k<N}\frac{a_k}{\sqrt{A_{k+1}}}
 \le\frac2{\sqrt L}\sum_{k<N}(\sqrt{A_{k+1}}-\sqrt{A_k})=2\sqrt{A/L}.
\]

The decrease of $V_k$ gives $V_k\ge f(\vecx)+d_k(\vecx_k)$. Hence
\[
 -\ip{\vecg_k}{\vecx_k}
 = f(0)-f(\vecx_k)+d_k(\vecx_k)-d_k(0)\le D+K_k .
\]
Define $p_k=a_k\norm{\vecdelta_k}/A_{k+1}$ and $Q_k=2h_kD+a_kJ_k+\norm{\vecs_k}^2$. Expanding $\norm{\vecx_{k+1}}^2$ with $\vecs_k=a_k\vecdelta_k/A_{k+1}-h_k\vecg_k$ and $2h_kK_k=a_kJ_k$ yields
\[
 \norm{\vecx_{k+1}}^2\le(\norm{\vecx_k}+p_k)^2+Q_k,\qquad
 r\le\sum_{k<N}p_k+\sqrt{\sum_{k<N}Q_k}.
\]
The second inequality follows by induction from $\sqrt{(p+\sqrt q)^2+w}\le p+\sqrt{q+w}$ for $p,q,w\ge0$. Since $p_k^2=(a_k A_k/A_{k+1})J_k$, Cauchy--Schwarz gives $(\sum_{k<N}p_k)^2\le AJ$. Summing the decrease inequality for $V_k$ and using $b_k\ge1$ gives $J+\sum_{k<N}\norm{\vecs_k}^2/a_k\le2D$. Thus
\[
 \sum_{k<N}Q_k\le2D(H+m)\le6D\sqrt{A/L}.
\]
Hence $r\le\sqrt{AJ}+\sqrt{6D\sqrt{A/L}}$. Applying the triangle inequality in $\R^2$ to $(r/\sqrt R,r)$ and using \eqref{eq:own-energy} gives
\[
 r\sqrt{1+1/R}\le\sqrt{r^2/R+AJ}+\sqrt{6D\sqrt{A/L}}
 \le \sqrt{2AD}\bigl(1+\sqrt3\,\sigma^{-1/4}\bigr).
\]
For $\norm{\vecu}\le r$, \eqref{eq:own-est} gives $f(\vecx)-f(\vecu)\le r^2/(2A)$. Combining this estimate with \eqref{eq:accel-signed} yields
\begin{equation}\label{eq:accel-combined}
 D\ge\frac{D^\star(r)}{1+\min\{\psi,\eta\}},\qquad
 \eta=\frac R{1+R}\bigl(1+\sqrt3\,\sigma^{-1/4}\bigr)^2 .
\end{equation}
As $\sigma\to\infty$, $2R-1=S_N/\sigma\to0$ uniformly over the admissible weights. Since $0<t-1<1/\sigma$ and $0<\kappa<1/\sigma$, we have $T\to1$. Hence $\psi\to1/2$ and $\eta\to1/3$. The coefficient in \eqref{eq:accel-combined} therefore tends to $3/4$. This limit concerns the lower bound alone.
\qed\end{proof}

For nominal weights $LA_N\ge(N+1)^2/4$ by Theorem~\ref{thm:accel}. The factor $3/5$ is convenient but conservative. For $N\ge2$ the estimates above give $\sigma(2T-3R)\ge9/200$ even for $w<1/6$. Thus $2/3-\psi\ge3/[200(\sigma+2)]$ since $\sigma T\le\sigma+2$. This gives a uniform gap on bounded $\sigma$, and $\psi\to1/2$ uniformly for large $\sigma$. Together with the one-step equality example in Section~\ref{sec:sharp}, this places the optimal uniform factor for the main iterate in $(3/5,\rho_\star]$.

\paragraph{Stopping at an auxiliary radius.}
Given $\Delta>0$, accept nominal weights while the auxiliary trials remain strictly inside $\ball(0,\Delta)$. At a first crossing, choose $a\in(0,\widehat a_k]$ with
\[
\norm{\vecz_k-a\nabla f(\vecy(a))}=\Delta,\qquad
\vecy(a)=\begin{cases}(A_k\vecx_k+a\vecz_k)/(A_k+a),&A_k>0,\\0,&k=0.\end{cases}
\]
The expression at $k=0$ extends continuously to $a=0$. The intermediate value theorem then provides a root on a first crossing. Each trial uses the gradient at its own $\vecy(a)$. If a crossing occurs, Theorem~\ref{thm:accel} gives a feasible half-decrease approximation.

\subsection{Frank--Wolfe on a fixed disk}\label{sec:fw}

On a compact convex set $P$, the first Frank--Wolfe step~\cite{Frank1956,Jaggi2013} has the form
\[
 \vecs\in\argmin_{\vecu\in P}\ip{\nabla f(\vecx_0)}{\vecu},\qquad
 \vecx(\theta)=\vecx_0+\theta(\vecs-\vecx_0),\qquad 0\le\theta\le1.
\]
Exact line search maximizes the objective decrease along this segment. Since the comparison radius varies with $\theta$, the stepsize that maximizes the decrease need not maximize the same-radius ratio. To isolate the effect of the search direction, we allow the stepsize rule to inspect the same-radius ratios for all $0<\theta\le1$ before choosing a step.

Richt\'arik and Tovmasyan~\cite[Sect.~5, Eqs.~(42)--(43)]{RichtarikTovmasyan2026}
give a family of triangles on which a prescribed Frank--Wolfe
step captures an arbitrarily small fraction of the best
\emph{linearized} decrease at its radius. We compare actual
objective decreases for all nonzero steps simultaneously. We keep
both $P$ and $f$ fixed and vary only the starting point. Our example
uses the unit-disk model of Halbey et al.~\cite{Halbey2026},
with the objective scaled by $1/2$.

\begin{proposition}[Failure along the entire first segment]\label{prop:FW}
Let $P=\ball(0,1)\subset\R^2$, $\vecp=(1,0)$ and
$f(\vecx)=\tfrac12\norm{\vecx-\vecp}^2$.
For every $t\in(0,1/2)$ there is an interior starting point
$\vecx_0$ with a unique linear minimizer $\vecs$ such that
\begin{equation}\label{eq:fw-sup}
 \sup_{0<\theta\le1}\mathcal R_{\vecx_0}(\vecx(\theta))=t .
\end{equation}
The ratio is well defined and strictly less than $t$ at every
positive step. The supremum is approached as $\theta\downarrow0$.
\end{proposition}

\begin{proof}
Set $b=\sqrt{1-t^2}$, $\alpha=(1-b)/b$ and
\[
 \vecs=(b,t),\qquad
 \vecx_0=\vecp-\alpha\vecs=(b,-\alpha t).
\]
Since $0<\alpha<1$, we have
$1-\norm{\vecx_0}^2=(1-\alpha^2)t^2>0$.
Also $\nabla f(\vecx_0)=-\alpha\vecs$ and $\norm{\vecs}=1$,
so $\vecs$ is the unique linear minimizer over the disk.
The segment is vertical, and its unit direction $\vece_2=(0,1)$
has inner product $t$ with the unit negative gradient $\vecs$.
For $0<\theta\le1$, write
$r=\norm{\vecx(\theta)-\vecx_0}=\theta(1+\alpha)t$.
Since $\vecx(\theta)=\vecx_0+r\vece_2$, the decrease is
\begin{equation}\label{eq:fw-drop}
 D_\theta:=f(\vecx_0)-f(\vecx(\theta))=\alpha tr-\tfrac12r^2.
\end{equation}

The distance from $\vecx_0$ to $\vecp$ is $\alpha$.
Moving directly toward $\vecp$ by $\min\{r,\alpha\}$ is feasible
by convexity and attains the minimum possible distance to $\vecp$
by the triangle inequality. Hence, with $a_+=\max\{a,0\}$,
\[
 D^\star(r)=\tfrac12\bigl[\alpha^2-(\alpha-r)_+^2\bigr]>0.
\]
Subtracting \eqref{eq:fw-drop} gives the identity
\begin{equation}\label{eq:fw-deficit}
 tD^\star(r)-D_\theta
 =\tfrac12(1-t)r^2+\tfrac12 t(r-\alpha)_+^2>0 .
\end{equation}
This bounds every ratio strictly by $t$. As $\theta\downarrow0$,
we have $D_\theta/r\to\alpha t$ and $D^\star(r)/r\to\alpha$,
which proves \eqref{eq:fw-sup}.\qed
\end{proof}

Thus a single choice of $t<\min\{\epsilon,1/2\}$ makes the ratio
smaller than $\epsilon$ for every nonzero step, including every
descent step. In particular, exact line search~\cite[Algorithm~3]{Jaggi2013} uniquely maximizes
\eqref{eq:fw-drop} at $r=\alpha t$, or
$\theta_\star=\alpha/(1+\alpha)=1-b$. Its ratio is
\[
 \mathcal R_{\vecx_0}(\vecx(\theta_\star))
 =\frac{t}{2-t}.
\]

The supremum in \eqref{eq:fw-sup} is exactly the cosine of the angle between the Frank--Wolfe direction and the negative gradient.
This angle can approach $\pi/2$, and no choice of stepsize can compensate for the resulting loss in the same-radius ratio.
On the same problem, PGD with $L=1$ reaches $\vecp$ in one step without a line search. The distinction persists even when the two methods are compared at the same displacement. 
Every Frank--Wolfe step that decreases $f$ has $0<r<2\alpha t<\alpha$. A projected gradient step of size $r/\alpha$ reaches $\vecx_0+r\vecs$ and attains $D^\star(r)$ exactly.
This first-step comparison is compatible with global convergence rates for Frank--Wolfe variants on polytopes~\cite{Lacoste2015}.

\section{Conclusion}\label{sec:conclusion}
Each projected gradient iterate attains a guaranteed fraction of the best objective decrease within its displacement radius, even when the original problem has no minimizer. 
With fixed stepsize $1/L$, the first step determines the sharp factor valid across all iterations, and all subsequent full iterates admit a strictly stronger uniform guarantee. 
The same extremal quadratic determines the slope of the affine bound in the squared radius when the sharp factor is retained and the bound is required on both sides of the attained radius. 
Together with a residual estimate, this bound yields a computable certificate for any prescribed radius.
For accelerated gradient, the guarantee depends on whether the radius is defined by the main or the auxiliary iterate.
For Frank--Wolfe, the first search direction alone can preclude a positive uniform same-radius guarantee, regardless of the stepsize rule.
For PGD, a natural open problem is to determine the sharp uniform factor for fixed stepsize $\gamma/L$ as a function of $\gamma\in(0,1)$.

\section*{Statements and Declarations}

\paragraph{Funding.} 
This work was supported by the National Natural Science Foundation of China (Grant
Nos. 125B2016, 12631012), the Academic Excellence Foundation of BUAA for PhD Students, and the China Scholarship Council Program.

\paragraph{Competing interests.} 
The authors declare no competing interests.

\paragraph{Availability of data and materials.} 
No datasets were used.

\paragraph{Statement.}
During the preparation of this manuscript, the authors used generative AI-assisted
tools for language refinement, manuscript formatting, reference organization, and checking
and refining proofs. The authors reviewed and revised all AI-assisted content and take full
responsibility for the accuracy, analyses, and conclusions presented in this work.

\clearpage
\appendix

\section{Scalar estimates for the multistep proof}\label{app:scalar}
We reduce powers of $c$ using $c^3=1-c-c^2$ and check signs using \eqref{eq:rootbounds}. The five polynomial tests below share a simple endpoint bound. If the coefficients of a polynomial $p$ are nonnegative through degree $m\ge1$ and nonpositive thereafter, then
\[
 p(t)\ge(1-t^m)p(0)+t^m p(1),\qquad 0\le t\le1.
\]
Indeed, $t^j\ge t^m$ for $1\le j\le m$ and $t^j\le t^m$ for $j>m$. Multiplication by the respective coefficients gives the same direction of inequality in both ranges.

\subsection{A polynomial certificate for two steps}\label{app:two}
Use the parameters in Lemma~\ref{lem:two}. If $\mathcal E(t)$ denotes the left-hand side of \eqref{eq:scalar} with $t=\tau$, substitution and $c^3=1-c-c^2$ give
\begin{equation}\label{eq:twopoly}
1-\mathcal E(t)=\frac{t\mathcal Q(t)}{\mathcal D(t)},\qquad \mathcal Q(t)=\sum_{j=0}^6b_jt^j,\qquad \mathcal D(t)=\sum_{j=0}^7d_jt^j,
\end{equation}
where
\begin{align*}
b_0&=2c-\tfrac12,&b_1&=4c^2+6c-\tfrac12,\\
b_2&=\tfrac{15}2c^2+4c+4,&b_3&=\tfrac{11}4c^2-\tfrac32c+\tfrac{23}4,\\
b_4&=-3c^2-\tfrac92c-1,&b_5&=-3c^2-\tfrac{15}4c-4,\\
b_6&=-\tfrac34c^2-c-\tfrac54,&&
\end{align*}
and
\begin{align*}
d_0&=1,&d_1&=c^2+\tfrac92c+\tfrac{13}2,\\
d_2&=\tfrac{17}2c^2+19c+18,&d_3&=\tfrac{67}4c^2+\tfrac{109}4c+26,\\
d_4&=\tfrac{41}4c^2+\tfrac{27}2c+\tfrac{61}4,&d_5&=-\tfrac{17}8c^2-\tfrac{17}4c-\tfrac{29}8,\\
d_6&=-\tfrac{17}4c^2-\tfrac{13}2c-\tfrac{29}4,&d_7&=-c^2-\tfrac32c-\tfrac74.
\end{align*}
The coefficients have the sign pattern above with $m=3$ for $\mathcal Q$ and $m=4$ for $\mathcal D$. Both constant terms are positive, and
\[
 \mathcal Q(1)=\tfrac52+\tfrac54c+\tfrac{15}2c^2>0,\qquad
 \mathcal D(1)=\tfrac{433}8+52c+\tfrac{233}8c^2>0 .
\]
Thus $\mathcal Q$ and $\mathcal D$ are positive on $[0,1]$.

\subsection{Uniform estimates for three or more steps}\label{app:uniform}
Throughout this subsection put $C=1+c$.

\paragraph{The mean estimate.}
For fixed $\varepsilon$, let
\[
F_\varepsilon(x)=\frac{(1-(c^{-1}-x)/4)^2}{(c^{-1}-x-\varepsilon)(c+x)}.
\]
If $\ell$ is affine and $d$ is positive and concave on an interval, the identity
\begin{equation}\label{eq:Jpartial}
 \frac{\ell(x)^2}{d(x)}=\sup_{s\in\R}\{2s\ell(x)-s^2d(x)\}
\end{equation}
exhibits the quotient as a convex function of $x$. The denominator of $F_\varepsilon$ is concave, and both factors are positive on $[0,(M-1)\varepsilon]$ since $c^{-1}-M\varepsilon=\rho+\tau\varepsilon$. Thus $F_\varepsilon$ is convex.

Let $z=(M-1)\varepsilon=1-(1+\tau)\varepsilon$. At $i\varepsilon$ the coefficient of $F_\varepsilon(z)$ in the chord interpolant is $i/(M-1)$. Its average for $i=0,\ldots,M-1$ is $1/2$. Averaging the chord bound and using $c^{-1}-1=\rho$ at the right endpoint gives
\[
\frac1M\sum_{i<M}F_\varepsilon(i\varepsilon)\le J(\varepsilon),
\]
where
\[
J(\varepsilon)=\frac12\left[\frac{(1-c^{-1}/4)^2}{c(c^{-1}-\varepsilon)}
+\frac{(1-[\rho+(1+\tau)\varepsilon]/4)^2}{(\rho+\tau\varepsilon)[C-(1+\tau)\varepsilon]}\right].
\]
At fixed $\tau\in(0,1]$, the first term of $J$ is convex in $\varepsilon$ on $[0,(2+\tau)^{-1}]$. In the second term the denominator has second derivative $-2\tau(1+\tau)$ and both factors are positive, since $C-(1+\tau)\varepsilon\ge c+1/(2+\tau)$. Applying \eqref{eq:Jpartial} again proves convexity of $J$.

It suffices to bound $J(\varepsilon)+3\tau\varepsilon/8$ at the two endpoints. At zero,
\[
\frac12-J(0)=\frac{6c^2-28c+16}{32c^2(1+c)^2}>0.
\]
At the other endpoint,
\[
\frac12-J((2+\tau)^{-1})-\frac{3\tau}{8(2+\tau)}=\frac P Q,
\]
where
\[
Q=(2+\tau)(2+\tau-c)[2\rho+(\rho+1)\tau][1+2c+c\tau]>0
\]
and
\begin{align*}
32P={}&(-308+386c+384c^2)+(-504+689c+556c^2)\tau\\
&+(-373+488c+348c^2)\tau^2+(-131+138c+111c^2)\tau^3\\
&+(-16+12c+14c^2)\tau^4.
\end{align*}
By \eqref{eq:rootbounds} the first two coefficients are positive and the remaining coefficients are negative. The endpoint test with $m=1$ gives $P>0$, since $P(0)>0$ and $32P(1)=3(471c^2+571c-444)>0$.

\paragraph{The bound on $U$.}
Let $R=\rho T$. The weights give
\[
p=\frac{\tau(R+1+\tau)}{(R+\tau)(1+C\tau)},\qquad w_M=\frac R{R+\tau}.
\]
Since $R\ge2\rho$,
\[
\frac{R+1+\tau}{\sqrt{R(R+\tau)}}\le1+\frac1\rho<\frac94<\sqrt6<2\sqrt C\le\frac{1+C\tau}{\sqrt\tau}.
\]
The last step is the arithmetic--geometric mean inequality. Squaring gives $p^2/w_M\le\tau$.

For the $M$ full steps, put $v=M\varepsilon=1-y$ and set
\[
 b_j=\frac{1}{c+j\varepsilon},\qquad
 m_j=\frac{1}{c+(j-\tfrac12)\varepsilon},\qquad 1\le j\le M.
\]
The weight formula and $C^2=c^{-1}+c$ give
\[
 \frac{1}{w_{j-1}}=\frac{C^2+\varepsilon}{c}\,b_j-\frac1c.
\]
Both $b_j$ and $m_j$ decrease with $j$. Chebyshev's sum inequality, followed by Jensen's inequality for the reciprocal, yields
\[
 \frac{\sum_{j=1}^M m_j b_j}{\sum_{j=1}^M b_j}
 \ge\frac1M\sum_{j=1}^M m_j
 \ge\frac{1}{c+v/2}\ge\frac{2}{C^2}.
\]
The last inequality uses $C^2-2c-v=1+c^2-v\ge0$. Since $m_j-b_j=(\varepsilon/2)m_j b_j$, it follows that
\[
 (C^2+\varepsilon)\varepsilon\sum_{j=1}^M b_j
 \le C^2\varepsilon\sum_{j=1}^M m_j
 \le C^2\int_0^v\frac{\mathrm{d}t}{c+t}.
\]
The second inequality applies the midpoint bound for the convex integrand on each interval of length $\varepsilon$. Thus $U=\sum_{j=1}^M1/w_{j-1}+p^2/w_M$ and $p^2/w_M\le\tau$ give
\[
 \frac{U}{T}\le W(v):=1-v-\frac vc+\frac{C^2}{c}\int_0^v\frac{\mathrm{d}t}{c+t}.
\]
Here $W'(v)=C(1-v)/[c(c+v)]\ge0$ on $[0,1]$. To bound $W(1)$ algebraically, observe that
\[
 Q_0(t)=\frac1c-\frac{C+1}{cC^2}t+\frac{t^2}{cC^2},\qquad
 Q_0(t)-\frac1{c+t}=\frac{t(1-t)^2}{cC^2(c+t)}\ge0
 \quad(0\le t\le1).
\]
Integrating $Q_0$ and using $c^3+c^2+c=1$ gives
\[
 \frac UT\le W(1)\le 1+\frac1{2c}+\frac1{3c^2}
 =\frac{13+7c+5c^2}{6},
\]
as required in \eqref{eq:U}.

\paragraph{The last-step estimate.}
To make the denominator reduction explicit, the last-step weights satisfy
\[
\frac{p\ell_M}{T}=\frac{\tau[\rho+(1+\tau)\varepsilon]}{1+C\tau},
\quad
2\tau\varepsilon^2h_M=\rho^2(2-\tau)+\rho\tau(1-c-\tau)\varepsilon.
\]
Since $h_M>0$,
\[
\frac{T^2(1-p\ell_M/(4T))^2}{h_M}
=\frac{2\tau\left(1-\dfrac{\tau[\rho+(1+\tau)\varepsilon]}{4(1+C\tau)}\right)^2}
{\rho^2(2-\tau)+\rho\tau(1-c-\tau)\varepsilon}.
\]
Multiplying \eqref{eq:last} by this positive denominator and dividing by $\tau>0$ reduces it to $H(\varepsilon)\ge0$, where
\[
H(\varepsilon)=\frac{27}{10}[\rho^2(2-\tau)+\rho\tau(1-c-\tau)\varepsilon]
-2\left(1-\frac{\tau[\rho+(1+\tau)\varepsilon]}{4(1+C\tau)}\right)^2.
\]
This function is concave in $\varepsilon$, so it suffices to check $0$ and $(2+\tau)^{-1}$. Write $D=1+C\tau$. The coefficient vector of $D^2H(0)$, in increasing powers of $\tau$, is
\[
\left(\frac{17-27c^2}{5},\frac{-67+186c+37c^2}{10},
\frac{-45-160c+397c^2}{40},-\frac{27(c+c^2)}5\right).
\]
For $D^2(2+\tau)^2H((2+\tau)^{-1})$, the coefficients are
\begin{align*}
v_0&=\frac{68-108c^2}{5},&v_1&=\frac{-83+426c-7c^2}{5},\\
v_2&=\frac{-1029+2396c+2700c^2}{40},&v_3&=\frac{-149-605c+367c^2}{20},\\
v_4&=\frac{-442-1210c-693c^2}{40},&v_5&=-\frac{27(1+c+c^2)}5.
\end{align*}
By \eqref{eq:rootbounds} the two coefficient lists have the sign pattern of our endpoint test, with $m=1$ and $m=2$, respectively. Both constant terms are positive. At $\tau=1$ the two values are
\[
 \frac{113c^2+368c-177}{40}>0,\qquad
 \frac{1605c^2+3168c-2105}{40}>0.
\]
The endpoint test proves \eqref{eq:last} and completes Lemma~\ref{lem:uniform}.


%
%

\bibliographystyle{spmpsci}      

\bibliography{references}


\end{document}